\documentclass{siamart251216}

\usepackage{lipsum}
\usepackage{graphicx}
\usepackage{epstopdf}
\usepackage{algorithmic}
\ifpdf
  \DeclareGraphicsExtensions{.eps,.pdf,.png,.jpg}
\else
  \DeclareGraphicsExtensions{.eps}
\fi
\usepackage{amsmath,amsfonts,amssymb,amscd,mathrsfs}
\usepackage{calc}
\usepackage{multicol}
\usepackage{empheq}
\usepackage{amsopn}

\usepackage{arydshln}
\usepackage[caption=false]{subfig}

\usepackage{graphicx}
\usepackage{booktabs,tabularx,array}
\usepackage{tikz}
\usetikzlibrary{arrows.meta,calc,patterns.meta,positioning}

\newcommand{\fla}[1]{\widetilde{#1}}
\newcommand{\EuL}{E_{u,0}}
\newcommand{\EuH}{E_{u,1}}
\newcommand{\EpL}{E_{p,0}}
\newcommand{\Div}{D_h}
\newcommand{\Layer}{\Omega_h^{\partial}}

\definecolor{HtL}{RGB}{90,13,67}

\crefname{section}{Section}{Sections}
\crefname{subsection}{Subsection}{Subsections}

\newsiamremark{remark}{Remark}
\crefname{remark}{Remark}{Remarks}
\Crefname{remark}{Remark}{Remarks}
\AddToHook{env/remark/begin}{\crefalias{theorem}{remark}}
\newsiamremark{hypothesis}{Hypothesis}
\crefname{hypothesis}{Hypothesis}{Hypotheses}
\newsiamthm{claim}{Claim}
\newsiamremark{fact}{Fact}
\crefname{fact}{Fact}{Facts}
\newsiamremark{assumption}{Assumption}
\crefname{assumption}{Assumption}{Assumptions}
\Crefname{assumption}{Assumption}{Assumptions}
\AddToHook{env/assumption/begin}{\crefalias{theorem}{assumption}}

\headers{Parametric Mixed Finite Elements}{D. Boffi and H. Li}

\title{Parametric Mixed Finite Elements
  for Stokes Flow on Curved Domains}

\newcommand{\kaustaffiliation}{Computer, Electrical and Mathematical Sciences
  and Engineering, King Abdullah University of Science and Technology (KAUST),
  \mbox{Saudi Arabia}}
\author{Daniele Boffi\thanks{\kaustaffiliation;
  Dipartimento di Matematica ``F.~Casorati'', University of Pavia, Italy;
  IMATI-CNR ``Enrico Magenes'', Pavia, Italy
  (\email{daniele.boffi@kaust.edu.sa}).}
  \and Huiteng Li\thanks{\kaustaffiliation{}
  (\email{huiteng.li@kaust.edu.sa}).}}

\ifpdf
\hypersetup{
  pdftitle={MFEM},
  pdfauthor={D. Boffi and H. Li}
}
\fi

\newsiamremark{example}{Example}
\begin{document}

\setcounter{footnote}{1}
\maketitle

\begin{abstract}
We analyze mixed finite element methods for the Stokes problem on curved domains
with velocity and pressure spaces defined by composition with the geometric map
from a straight-sided companion mesh.
First, we prove that for any conforming pair,
the discrete inf-sup constants $\beta_h$ on the curved mesh
and $\widetilde\beta_h$ on its straight-sided companion satisfy
$|\beta_h-\widetilde\beta_h|\le Ch$.
Uniform inf-sup stability on curved meshes therefore reduces
to that on their straight-sided companions;
in particular, $k$-th order parametric Hood--Taylor pairs
$\mathcal P^k/\mathcal P^{k-1}$ ($k\ge2$) are uniformly stable
in two and three dimensions under a mild mesh condition.
Second, for a geometry order $g$ independent of the finite element degrees,
we bound the velocity $H^1$ and pressure $L^2$ errors
by the best-approximation error
plus a geometric error of order $h^{g+1/2}$,
which improves to $h^{g+1}$ for the velocity $L^2$ error
under a dual approximation property.
Relying on a boundary strip estimate for weak Stokes solutions,
the geometric error bounds hold for $L^2$ data
on Lipschitz domains and shape-regular meshes.
These results recover the rates $h^{3/2}$ and $h^2$
known for scalar problems on straight-sided meshes ($g=1$)
and yield optimal convergence for parametric Hood--Taylor elements,
as illustrated by numerical experiments in two and three dimensions.
\end{abstract}



\section{Introduction}
\label{sec:intro}

Mixed finite element approximations of incompressible flow on curved domains
require both a stable velocity-pressure pair and a boundary representation
accurate enough to preserve the convergence order of the finite element spaces.
We study these two requirements for the stationary Stokes problem
\begin{equation}\label{eq:strong-stokes}
\begin{cases}
-\Delta\mathbf u+\nabla p=\mathbf f,\quad \nabla\!\cdot\mathbf u=0
  & \text{in }\Omega,\\
\mathbf u=0 & \text{on }\partial\Omega,
\end{cases}
\end{equation}
where $\Omega\subset\mathbb R^d$, $d\in\{2,3\}$, is a bounded Lipschitz domain
with curved boundary, and $\int_\Omega p\,dx=0$.
We consider boundary-fitted parametric simplicial meshes
whose interior elements are affine
and whose boundary elements are polynomially mapped,
allowing the geometry degree to be lower than, equal to, or higher than
the velocity degree
(subparametric, isoparametric, or superparametric approximations, respectively).

Because polynomial element maps only approximate $\partial\Omega$,
the computational domain $\Omega_h$ generally differs from $\Omega$.
An error analysis must therefore account for discrete inf-sup stability,
finite element approximation,
and the domain mismatch between $\Omega_h$ and $\Omega$.
Isoparametric analyses typically tie these aspects together
by matching the geometry degree to the velocity degree.
Treating them separately clarifies what geometric control preserves stability
and how boundary approximation limits accuracy
when its order differs from the polynomial degrees of velocity and pressure.
This is particularly important for discretizations of the Stokes problem
in which velocities and pressures are approximated
with different polynomial degrees.

Mixed finite element theory for the Stokes problem on affine meshes
is classical~\cite{boffi2013mixed},
including the stability of higher-order Hood--Taylor
elements~\cite{boffi1994stability,boffi1997three}.
On curved domains,
Stenberg's macroelement technique covers certain parametric
examples~\cite{stenberg1984analysis},
and stability has been proved for specific Piola-type
constructions~\cite{bae2004curved,neilan2021curved}.
Although parametric Hood--Taylor elements are routinely used in practice,
their stability on curved meshes is commonly invoked
by reference to the affine theory
(see, e.g.,~\cite[Lemma~3.3]{rao2025ale}),
and von~Wahl, Rebholz, and Scott~\cite{vonWahl2026benchmark} recently noted
that a proof is missing.
While the continuous inf-sup constant is stable
under small Lipschitz domain deformations~\cite{bernardi2016continuity},
discrete stability depends on the element pair and how its spaces are mapped.
We prove that for every conforming pair
defined by composition with the geometric map,
the discrete inf-sup constants on a curved mesh
and on its straight-sided companion differ by $\mathcal O(h)$.
In particular, Hood--Taylor pairs $\mathcal P^k/\mathcal P^{k-1}$ ($k\ge2$)
with degree-$k$ element maps are uniformly stable in two and three dimensions
under a mild condition on the boundary elements.

Curved finite element constructions and interpolation bounds
on fitted meshes are well
known~\cite{ciarlet1972interpolation,lenoir1986optimal,bernardi1989optimal},
as is polygonal domain approximation~\cite{thomee1973polygonal}.
For scalar elliptic problems on straight-sided meshes,
the $H^1$ rate $h^{3/2}$ goes back to Strang and
Fix~\cite{strang1973analysis},
and both the $H^1$ rate $h^{3/2}$ and the $L^2$ rate $h^2$
were recently proved under general assumptions
in~\cite{boffi2026piecewise};
for Stokes flow, reduced rates on polygonal approximations have been observed
in~\cite{neilan2021curved}
and mitigated via boundary corrections in~\cite{ruas2019accuracy}.
Here we derive error estimates for mixed Stokes approximations
with an arbitrary geometry order $g$,
independent of the finite element degrees.
Using a boundary strip estimate for weak Stokes solutions
on Lipschitz domains~\cite{xu2017convergence},
we obtain geometric error bounds of order $h^{g+1/2}$ in the energy norm
(velocity $H^1$ and pressure $L^2$)
and $h^{g+1}$ in the velocity $L^2$ norm
without assuming global $H^2\times H^1$ regularity.

A complementary line of work enforces pointwise divergence-free velocities
on curved meshes through specialized constructions,
including the modified parametric Scott--Vogelius
methods~\cite{neilan2021curved,neilanotus2023stable,durstneilan2024general}
and three-dimensional parametric
methods~\cite{li2025divfree3d,chen2026curved3d}.
By contrast, we study standard $H^1$-conforming pairs
obtained directly by composition with the geometric map,
such as parametric Hood--Taylor and MINI elements,
for which zero divergence is not enforced pointwise on curved elements.

Our analysis decouples stability and accuracy through two comparison maps
(\cref{fig:maps}):
$\fla\Psi_h:\fla\Omega_h\to\Omega_h$ from the straight-sided companion domain
satisfies $D\fla\Psi_h=I+\mathcal O(h)$,
while $\Phi_h:\Omega_h\to\Omega$ satisfies $D\Phi_h=I+\mathcal O(h^g)$
and equals the identity outside the boundary element layer.
Denoting by $\beta_h$ and $\fla\beta_h$ the discrete inf-sup constants
on $\Omega_h$ and $\fla\Omega_h$,
by $(\mathbf u_h,p_h)$ the discrete solution,
and by $(\mathbf u^\sharp,p^\sharp)$ the exact solution
transported to $\Omega_h$ via $\Phi_h$,
our main estimates read
\begin{align}
|\beta_h-\fla\beta_h|&\le Ch,
\label{eq:intro-stability}\\
\|\mathbf u^\sharp-\mathbf u_h\|_{1,\Omega_h}
+\|p^\sharp-p_h\|_{0,\Omega_h}
&\le C\bigl(h^{r_u}+h^{r_p}+h^{g+1/2}\bigr),
\label{eq:intro-energy}\\
\|\mathbf u^\sharp-\mathbf u_h\|_{0,\Omega_h}
&\le C\bigl(h^{r_u+1}+h^{r_p+1}+h^{g+1}\bigr).
\label{eq:intro-l2}
\end{align}
Estimate \eqref{eq:intro-stability} holds for any conforming pair
(\cref{thm:infsup-comparison}).
In \eqref{eq:intro-energy}--\eqref{eq:intro-l2},
$h^{r_u}$ and $h^{r_p}$ denote the velocity and pressure
best-approximation rates,
which depend on the polynomial degrees and the regularity of $(\mathbf u,p)$.
The geometric term $h^{g+1/2}$ in \eqref{eq:intro-energy} requires only
$\mathbf f\in[L^2(\Omega)]^d$ and shape-regular meshes,
without quasi-uniformity (\cref{thm:abstract-strang}),
whereas \eqref{eq:intro-l2} assumes a first-order approximation property
for the dual problem,
satisfied for instance under dual $H^2\times H^1$ regularity
(\cref{thm:velocity-l2}).
When errors on $\Omega_h$ are measured directly
against extensions of $(\mathbf u,p)$,
$H^2\times H^1$ regularity is needed only
near the approximated part of $\partial\Omega$
(\cref{cor:computed}).

For Hood--Taylor pairs $\mathcal P^k/\mathcal P^{k-1}$ ($k\ge2$)
with degree-$k$ element maps,
these results yield uniform stability and, for smooth solutions,
the optimal rates $h^k$ in \eqref{eq:intro-energy}
and $h^{k+1}$ in \eqref{eq:intro-l2} in two and three dimensions
(\cref{thm:concrete-order-k}).
On straight-sided meshes ($g=1$),
the geometric terms reduce to $h^{3/2}$ and $h^2$,
as for scalar problems~\cite{boffi2026piecewise}.
Estimate \eqref{eq:intro-stability} also shows that Scott--Vogelius pairs
$\mathcal P^k/\mathcal P^{k-1}_{\mathrm{disc}}$ are not uniformly stable
on meshes with nearly singular boundary vertices
(\cref{prop:sv-two-triangle}).

\Cref{sec:abstract} states the geometric and stability assumptions;
\cref{sec:analysis} proves the stability comparison and error estimates;
\cref{sec:verification} verifies the assumptions
for Hood--Taylor, MINI, and Scott--Vogelius pairs and for Lenoir meshes;
\cref{sec:numerics} reports numerical experiments;
and \cref{sec:conclusion} concludes the paper.

\section{Setting}
\label{sec:abstract}

\subsection{Meshes and comparison maps}
\label{sec:maps}

Let $\Omega\subset\mathbb R^d$, $d\in\{2,3\}$, be a bounded Lipschitz domain.
We consider a conforming and shape-regular family
of parametric simplicial meshes $\mathcal T_h$
of computational domains $\Omega_h$;
quasi-uniformity is not assumed.
Each element $K\in\mathcal T_h$ has the same vertices
as a straight simplex $\fla K$;
these simplices form the straight-sided companion mesh $\fla{\mathcal T}_h$
of the polyhedral domain $\fla\Omega_h$.
We set $h_K:=\operatorname{diam}(\fla K)$ and $h:=\max_{K\in\mathcal T_h}h_K$.
Throughout, $C$ denotes a generic constant independent of $h$.

The analysis compares $\Omega_h$ with $\fla\Omega_h$ and with $\Omega$
through two maps.

\begin{assumption}[Comparison maps]
\label{ass:maps}
For every $h$, there are bi-Lipschitz homeomorphisms
$\fla\Psi_h:\fla\Omega_h\to\Omega_h$,
with $\fla\Psi_h(\fla K)=K$ for every element,
and $\Phi_h:\Omega_h\to\Omega$ such that
\begin{itemize}
\item[(a)] $\|D\fla\Psi_h-I\|_{L^\infty(\fla\Omega_h)}\le Ch$;
\item[(b)] $\|\Phi_h-I\|_{L^\infty(\Omega_h)}\le Ch^{g+1}$ and
  $\|D\Phi_h-I\|_{L^\infty(\Omega_h)}\le Ch^{g}$ for some $g\ge1$;
\item[(c)] $\Phi_h$ is the identity on every element $K\in\mathcal T_h$ with
  $\overline K\cap\partial\Omega_h=\emptyset$.
\end{itemize}
\end{assumption}

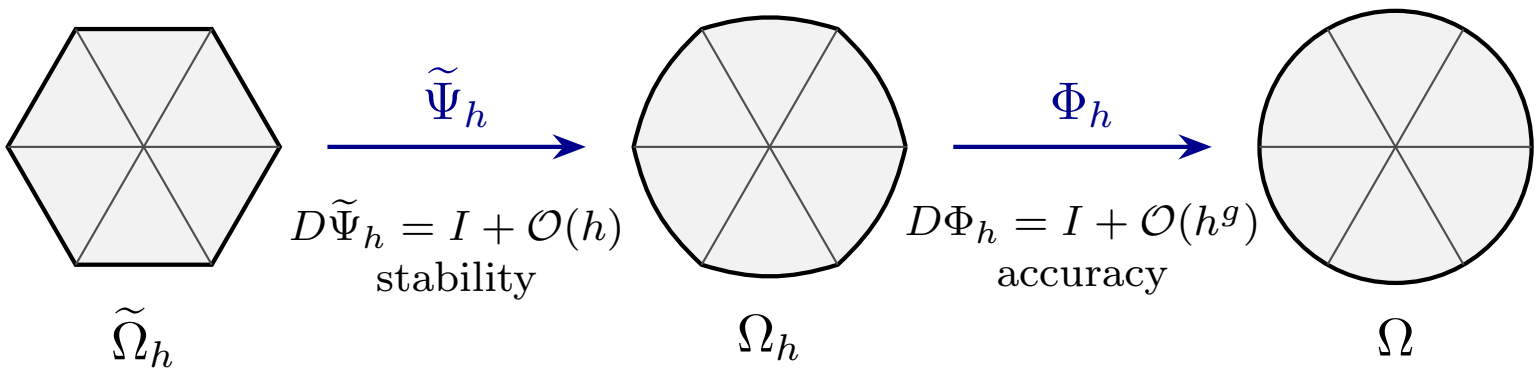
\begin{figure}[!htbp]
\centering
\begin{tikzpicture}[scale=0.9,
  dom/.style={thick, fill=gray!10},
  msh/.style={gray!60!black, thin},
  map/.style={-{Stealth[length=2.2mm]}, thick, blue!55!black}]
  \draw[dom] (0:1) -- (60:1) -- (120:1) -- (180:1) -- (240:1) -- (300:1)
    -- cycle;
  \foreach \a in {0,60,...,300} \draw[msh] (0,0) -- (\a:1);
  \node at (0,-1.4) {$\fla\Omega_h$};
  \begin{scope}[xshift=4.6cm]
    \draw[dom] (0:1) to[bend right=17] (60:1) to[bend right=17] (120:1)
      to[bend right=17] (180:1) to[bend right=17] (240:1)
      to[bend right=17] (300:1) to[bend right=17] (0:1);
    \foreach \a in {0,60,...,300} \draw[msh] (0,0) -- (\a:1);
    \node at (0,-1.4) {$\Omega_h$};
  \end{scope}
  \begin{scope}[xshift=9.2cm]
    \draw[dom] (0,0) circle (1);
    \foreach \a in {0,60,...,300} \draw[msh] (0,0) -- (\a:1);
    \node at (0,-1.4) {$\Omega$};
  \end{scope}
  \draw[map] (1.35,0) -- node[above] {$\fla\Psi_h$} (3.25,0);
  \node[align=center, font=\footnotesize] at (2.3,-0.75)
    {$D\fla\Psi_h=I+\mathcal O(h)$\\stability};
  \draw[map] (5.95,0) -- node[above] {$\Phi_h$} (7.85,0);
  \node[align=center, font=\footnotesize] at (6.9,-0.75)
    {$D\Phi_h=I+\mathcal O(h^{g})$\\accuracy};
\end{tikzpicture}
\caption{The comparison maps of \cref{ass:maps}.
The derivative of $\fla\Psi_h$ differs from the identity by $\mathcal O(h)$,
which is used in the stability comparison (\cref{thm:infsup-comparison});
$\Phi_h$ differs from the identity by $\mathcal O(h^{g+1})$,
and its derivative by $\mathcal O(h^{g})$,
which determines the geometric error (\cref{thm:abstract-strang}).}
\label{fig:maps}
\end{figure}

The stability comparison uses only part~(a).
We call $g$ the \emph{geometry order}:
part~(b) alone yields a geometric error of order $h^g$,
which part~(c) and a boundary strip estimate for the Stokes solution
(\cref{lem:stokes-strip}) improve to $h^{g+1/2}$;
see \cref{fig:maps}.

Maps with properties~(a)--(c) are provided
by the construction of Lenoir~\cite{lenoir1986optimal}
for domains with a piecewise smooth boundary
whose corners and edges are matched by the mesh,
with $g=\ell$ for element maps of degree~$\ell$;
see \cref{sec:lenoir,sec:regimes}.
For $\ell=1$, this construction gives straight-sided meshes
with boundary vertices on $\partial\Omega$.

\subsection{Mixed finite element pairs}
\label{sec:pairs}

For a bounded Lipschitz domain $D\subset\mathbb R^d$, we set
\begin{equation}\label{eq:forms}
a_D(\mathbf v,\mathbf w):=(\nabla\mathbf v,\nabla\mathbf w)_D,
\qquad
b_D(\mathbf v,q):=-(\nabla\!\cdot\mathbf v,q)_D,
\end{equation}
and write $\|\cdot\|_{m,D}:=\|\cdot\|_{H^m(D)}$ and
$|\cdot|_{1,D}:=\|\nabla\cdot\|_{0,D}$.

On the companion mesh, let
$\fla{\mathrm U}_h\times\fla{\mathrm P}_h
\subset[H^1_0(\fla\Omega_h)]^d\times L^2_0(\fla\Omega_h)$
be a conforming pair of finite element spaces.
The corresponding pair on $\mathcal T_h$ is defined by composition,
\begin{equation}
\label{eq:pushforward-spaces}
\begin{aligned}
\mathrm U_h
&:=\{\fla{\mathbf v}_h\circ\fla\Psi_h^{-1}:
       \fla{\mathbf v}_h\in\fla{\mathrm U}_h\},\\
\mathrm P_h
&:=\{q_h\in L^2_0(\Omega_h):
       q_h\circ\fla\Psi_h\in\fla{\mathrm P}_h\oplus\mathbb R\}.
\end{aligned}
\end{equation}
The discrete inf-sup constants of the two pairs are
\begin{equation}\label{eq:infsup-constants}
\begin{aligned}
\fla\beta_h&:=\inf_{\fla q_h\in\fla{\mathrm P}_h}\,
\sup_{\fla{\mathbf v}_h\in\fla{\mathrm U}_h}
\frac{b_{\fla\Omega_h}(\fla{\mathbf v}_h,\fla q_h)}
     {\|\fla{\mathbf v}_h\|_{1,\fla\Omega_h}\,\|\fla q_h\|_{0,\fla\Omega_h}},\\
\beta_h&:=\inf_{q_h\in\mathrm P_h}\,
\sup_{\mathbf v_h\in\mathrm U_h}
\frac{b_{\Omega_h}(\mathbf v_h,q_h)}
     {\|\mathbf v_h\|_{1,\Omega_h}\,\|q_h\|_{0,\Omega_h}}.
\end{aligned}
\end{equation}
Since the polyhedral domains $\fla\Omega_h$ vary with $h$,
a positive lower bound on $\fla\beta_h$ independent of $h$
expresses discrete inf-sup stability
uniformly across both the meshes and the domains
(cf.~\cite[Section~4.3]{eickmann2026trace}).
This is our sole stability assumption.

\begin{assumption}[Stability on the companion mesh]
\label{ass:stability}
There is $\fla\beta>0$, independent of $h$,
such that $\fla\beta_h\ge\fla\beta$ for all $h$.
Note that this is not the usual inf-sup condition
since the domain $\fla\Omega_h$ varies with $h$.
\end{assumption}

In \cref{sec:stability-verification}, we verify \cref{ass:stability}
for Hood--Taylor and MINI pairs,
and for Scott--Vogelius pairs on Alfeld refinements.
By contrast, for Scott--Vogelius pairs on meshes with nearly singular boundary
vertices~\cite[Section~3.4]{gjerde2024verification},
$\fla\beta_h$ may be positive for every $h$ while $\fla\beta_h\le Ch$
(\cref{prop:sv-two-triangle}),
so that \cref{ass:stability} fails.

\subsection{Lifts}
\label{sec:lifts}

For a function $\mathbf v$ on the exact domain $\Omega$,
its lift to the computational domain $\Omega_h$ is
$\mathbf v^\sharp:=\mathbf v\circ\Phi_h$;
in particular,
\begin{equation}\label{eq:velocity-load-lifts}
\mathbf u^\sharp:=\mathbf u\circ\Phi_h,
\qquad
\mathbf f^\sharp:=\mathbf f\circ\Phi_h.
\end{equation}
In the reverse direction,
a function $\mathbf v_h$ on $\Omega_h$ is lifted to $\Omega$ by
\begin{equation}\label{eq:inverse-lift}
\mathbf v_h^\flat:=\mathbf v_h\circ\Phi_h^{-1}.
\end{equation}
Since $\Phi_h$ maps $\partial\Omega_h$ onto $\partial\Omega$,
both lifts preserve homogeneous Dirichlet boundary conditions.

The pressures in $\mathrm P_h$ have zero mean on $\Omega_h$,
and the exact pressure is compared with them.
We therefore lift $q\in L^2_0(\Omega)$ to $q^\sharp\in L^2_0(\Omega_h)$ by
\begin{equation}\label{eq:pressure-lift}
q^\sharp:=q\circ\Phi_h
-\frac{1}{|\Omega_h|}\int_{\Omega_h}q\circ\Phi_h\,dx;
\end{equation}
in particular, $p^\sharp$ denotes this lift of the exact pressure.

\begin{remark}[Zero-mean normalization]
\label{rem:pressure-mean}
Composition with $\fla\Psi_h^{-1}$ or $\Phi_h$ does not preserve
zero mean values.
Allowing an additive constant in \eqref{eq:pushforward-spaces}
and subtracting the mean in \eqref{eq:pressure-lift}
ensure that $p^\sharp-p_h\in L^2_0(\Omega_h)$,
where pressures are controlled by the inf-sup condition,
without affecting $b_{\Omega_h}(\mathbf v,\cdot)$
for $\mathbf v\in[H^1_0(\Omega_h)]^d$
since $b_{\Omega_h}(\mathbf v,1)=0$.
\end{remark}

\section{Stability and error analysis}
\label{sec:analysis}

We first compare the discrete inf-sup constants
on the curved and companion meshes,
and then derive geometric consistency and error bounds on $\Omega_h$.

\subsection{Comparison of \texorpdfstring{$\beta_h$ and $\fla\beta_h$}%
  {the two inf-sup constants}}
\label{sec:stability}

\begin{theorem}[Stability comparison]
\label{thm:infsup-comparison}
Let \cref{ass:maps}(a) hold.
Then
\begin{equation}\label{eq:infsup-comparison}
|\beta_h-\fla\beta_h|
\le C_d\,\|D\fla\Psi_h-I\|_{L^\infty(\fla\Omega_h)}
\le Ch,
\end{equation}
where $C_d$ depends only on $d$.
Consequently, the pairs $\mathrm U_h\times\mathrm P_h$
are uniformly inf-sup stable as $h\to0$
if and only if the pairs $\fla{\mathrm U}_h\times\fla{\mathrm P}_h$ are.
Under \cref{ass:stability}, $\beta_h\ge\fla\beta/2$
whenever the right-hand side $Ch$ of \eqref{eq:infsup-comparison}
is at most $\fla\beta/2$.
\end{theorem}

The proof uses the following properties of composition with $\fla\Psi_h$.

\begin{lemma}[Composition with $\fla\Psi_h$]
\label{lem:divergence-perturbation}
Let $\delta:=\|D\fla\Psi_h-I\|_{L^\infty(\fla\Omega_h)}\le\frac12$.
For $\fla{\mathbf v}\in[H^1_0(\fla\Omega_h)]^d$
and $\fla q\in L^2_0(\fla\Omega_h)$,
let $\mathbf v:=\fla{\mathbf v}\circ\fla\Psi_h^{-1}$,
and let $q$ be $\fla q\circ\fla\Psi_h^{-1}$ minus its mean over $\Omega_h$.
Then, with a generic constant $C_d$ that depends only on $d$,
\begin{align}
(1+C_d\delta)^{-1}\|\fla{\mathbf v}\|_{1,\fla\Omega_h}
&\le\|\mathbf v\|_{1,\Omega_h}
\le(1+C_d\delta)\,\|\fla{\mathbf v}\|_{1,\fla\Omega_h},
\label{eq:psi-norm-equiv}\\
(1+C_d\delta)^{-1}\|\fla q\|_{0,\fla\Omega_h}
&\le\|q\|_{0,\Omega_h}
\le(1+C_d\delta)\,\|\fla q\|_{0,\fla\Omega_h},
\label{eq:psi-pressure-equiv}\\
\bigl|b_{\Omega_h}(\mathbf v,q)-b_{\fla\Omega_h}(\fla{\mathbf v},\fla q)\bigr|
&\le C_d\,\delta\,|\fla{\mathbf v}|_{1,\fla\Omega_h}\,
\|\fla q\|_{0,\fla\Omega_h}.
\label{eq:divergence-perturbation}
\end{align}
\end{lemma}

\begin{proof}
Let $A:=D\fla\Psi_h$ and $J:=|\det A|$.
Since $|A-I|\le\delta\le\frac12$ almost everywhere in $\fla\Omega_h$,
the singular values of $A$ lie in $[1-\delta,1+\delta]$.
Hence $A$ is invertible, $A^{-1}-I=A^{-1}(I-A)$, and
\begin{equation}\label{eq:psi-matrix-bounds}
|A^{-1}|\le(1-\delta)^{-1},
\qquad
|A^{-1}-I|\le2\delta,
\qquad
(1-\delta)^d\le J\le(1+\delta)^d .
\end{equation}
The change of variables $x=\fla\Psi_h(\fla x)$
transforms integrals and gradients according to
\begin{equation}\label{eq:psi-change}
\int_{\Omega_h}\varphi\,dx
=\int_{\fla\Omega_h}(\varphi\circ\fla\Psi_h)\,J\,d\fla x,
\qquad
(\nabla\mathbf v)\circ\fla\Psi_h=\nabla\fla{\mathbf v}\,A^{-1}.
\end{equation}

We first prove \eqref{eq:psi-norm-equiv}.
By \eqref{eq:psi-change},
\[
\|\mathbf v\|_{1,\Omega_h}^2
=\int_{\fla\Omega_h}\bigl(|\fla{\mathbf v}|^2
+|\nabla\fla{\mathbf v}\,A^{-1}|^2\bigr)J\,d\fla x .
\]
Since
$(1+\delta)^{-1}|\nabla\fla{\mathbf v}|
\le|\nabla\fla{\mathbf v}\,A^{-1}|
\le(1-\delta)^{-1}|\nabla\fla{\mathbf v}|$,
the bounds for $J$ in \eqref{eq:psi-matrix-bounds} give
\[
(1-\delta)^{d}(1+\delta)^{-2}\,\|\fla{\mathbf v}\|_{1,\fla\Omega_h}^2
\le\|\mathbf v\|_{1,\Omega_h}^2
\le(1+\delta)^{d}(1-\delta)^{-2}\,\|\fla{\mathbf v}\|_{1,\fla\Omega_h}^2,
\]
which is \eqref{eq:psi-norm-equiv} because $\delta\le\frac12$.

For \eqref{eq:psi-pressure-equiv},
recall that the mean value of a function
is its best $L^2$ approximation by constants.
Hence, by \eqref{eq:psi-change},
\[
\|q\|_{0,\Omega_h}^2
=\min_{c\in\mathbb R}\|\fla q\circ\fla\Psi_h^{-1}-c\|_{0,\Omega_h}^2
=\min_{c\in\mathbb R}\int_{\fla\Omega_h}|\fla q-c|^2J\,d\fla x .
\]
The choice $c=0$ gives
$\|q\|_{0,\Omega_h}^2\le(1+\delta)^d\|\fla q\|_{0,\fla\Omega_h}^2$.
Conversely, $\fla q$ has zero mean on $\fla\Omega_h$, so that
$\|\fla q-c\|_{0,\fla\Omega_h}^2
=\|\fla q\|_{0,\fla\Omega_h}^2+c^2|\fla\Omega_h|
\ge\|\fla q\|_{0,\fla\Omega_h}^2$
for every $c\in\mathbb R$, and therefore
$\|q\|_{0,\Omega_h}^2\ge(1-\delta)^d\|\fla q\|_{0,\fla\Omega_h}^2$.

It remains to prove \eqref{eq:divergence-perturbation}.
Since $\mathbf v$ vanishes on $\partial\Omega_h$,
we have $\int_{\Omega_h}\nabla\!\cdot\mathbf v\,dx=0$,
and the constant subtracted in $q$
does not contribute to $b_{\Omega_h}(\mathbf v,q)$.
By \eqref{eq:psi-change},
$(\nabla\!\cdot\mathbf v)\circ\fla\Psi_h
=\operatorname{tr}(\nabla\fla{\mathbf v}\,A^{-1})
=\nabla\fla{\mathbf v}:A^{-T}$, and therefore
\[
b_{\Omega_h}(\mathbf v,q)-b_{\fla\Omega_h}(\fla{\mathbf v},\fla q)
=-\int_{\fla\Omega_h}\nabla\fla{\mathbf v}:
\bigl(JA^{-T}-I\bigr)\,\fla q\,d\fla x .
\]
By \eqref{eq:psi-matrix-bounds},
$|JA^{-T}-I|\le|J-1|\,|A^{-1}|+|A^{-1}-I|\le C_d\delta$,
and the Cauchy--Schwarz inequality proves \eqref{eq:divergence-perturbation}.
\end{proof}

\begin{proof}[Proof of \cref{thm:infsup-comparison}]
Let $\delta:=\|D\fla\Psi_h-I\|_{L^\infty(\fla\Omega_h)}$.
Both inf-sup constants lie in $[0,\sqrt d\,]$, because
$|b_D(\mathbf v,q)|\le\sqrt d\,|\mathbf v|_{1,D}\,\|q\|_{0,D}$.
Hence \eqref{eq:infsup-comparison} holds with $C_d=2\sqrt d$
if $\delta>\frac12$.
Let $\delta\le\frac12$.
By \eqref{eq:pushforward-spaces},
the maps $\fla{\mathbf v}_h\mapsto\mathbf v_h$ and $\fla q_h\mapsto q_h$
of \cref{lem:divergence-perturbation} are bijections
of $\fla{\mathrm U}_h$ onto $\mathrm U_h$
and of $\fla{\mathrm P}_h$ onto $\mathrm P_h$.

Let $q_h\in\mathrm P_h$ be the image of $\fla q_h\in\fla{\mathrm P}_h$.
The supremum in the definition \eqref{eq:infsup-constants} of $\fla\beta_h$
implies a nonzero $\fla{\mathbf v}_h\in\fla{\mathrm U}_h$ with
\begin{equation}\label{eq:straight-test-function}
b_{\fla\Omega_h}(\fla{\mathbf v}_h,\fla q_h)
\ge\fla\beta_h\,\|\fla{\mathbf v}_h\|_{1,\fla\Omega_h}\,
\|\fla q_h\|_{0,\fla\Omega_h}.
\end{equation}
Testing with
$\mathbf v_h:=\fla{\mathbf v}_h\circ\fla\Psi_h^{-1}\in\mathrm U_h$,
we obtain from \eqref{eq:divergence-perturbation},
\eqref{eq:straight-test-function}, and
\eqref{eq:psi-norm-equiv}--\eqref{eq:psi-pressure-equiv} that
\begin{align*}
b_{\Omega_h}(\mathbf v_h,q_h)
&\ge b_{\fla\Omega_h}(\fla{\mathbf v}_h,\fla q_h)
-C_d\delta\,\|\fla{\mathbf v}_h\|_{1,\fla\Omega_h}
\|\fla q_h\|_{0,\fla\Omega_h}\\
&\ge(\fla\beta_h-C_d\delta)\,
\|\fla{\mathbf v}_h\|_{1,\fla\Omega_h}\|\fla q_h\|_{0,\fla\Omega_h}\\
&\ge\bigl(\fla\beta_h(1+C_d\delta)^{-2}-C_d\delta(1+C_d\delta)^{2}\bigr)
\|\mathbf v_h\|_{1,\Omega_h}\|q_h\|_{0,\Omega_h}.
\end{align*}
Since $\delta\le\frac12$,
the factor in the last line is at least $\fla\beta_h-C_d\delta$
after adjusting $C_d$;
as $q_h\in\mathrm P_h$ is arbitrary, $\beta_h\ge\fla\beta_h-C_d\delta$.
Conversely,
for any $\fla q_h\in\fla{\mathrm P}_h$ with corresponding $q_h\in\mathrm P_h$,
choosing a nonzero $\mathbf v_h\in\mathrm U_h$
that attains the supremum for $q_h$
and testing $b_{\fla\Omega_h}(\cdot,\fla q_h)$
with $\fla{\mathbf v}_h=\mathbf v_h\circ\fla\Psi_h$
gives $\fla\beta_h\ge\beta_h-C_d\delta$.
Combining both inequalities with \cref{ass:maps}(a)
establishes \eqref{eq:infsup-comparison},
from which the remaining claims follow directly.
\end{proof}

\subsection{Discrete problem and geometric consistency}
\label{sec:consistency}

By \cref{ass:maps}(b), the domains $\Omega_h$ lie in a bounded set.
Let $N\subset\mathbb R^d$ be an open ball containing $\overline\Omega$
and $\overline{\cup_{h}\Omega_h}$,
and let $\mathbf f\in[L^2(N)]^d$.
The weak form of \eqref{eq:strong-stokes},
with the restriction of $\mathbf f$ to $\Omega$ as the load,
is to find $(\mathbf u,p)\in[H^1_0(\Omega)]^d\times L^2_0(\Omega)$ such that
\begin{equation}\label{eq:continuous-problem}
a_\Omega(\mathbf u,\mathbf v)+b_\Omega(\mathbf v,p)
=(\mathbf f,\mathbf v)_\Omega
\quad\forall\mathbf v\in[H^1_0(\Omega)]^d,
\qquad
b_\Omega(\mathbf u,q)=0
\quad\forall q\in L^2_0(\Omega).
\end{equation}
The discrete problem on $\Omega_h$ is to find
$(\mathbf u_h,p_h)\in\mathrm U_h\times\mathrm P_h$ such that
\begin{equation}\label{eq:discrete-problem}
\begin{aligned}
a_{\Omega_h}(\mathbf u_h,\mathbf v_h)
+b_{\Omega_h}(\mathbf v_h,p_h)
&=(\mathbf f,\mathbf v_h)_{\Omega_h}
&&\forall\mathbf v_h\in\mathrm U_h,\\
b_{\Omega_h}(\mathbf u_h,q_h)&=0
&&\forall q_h\in\mathrm P_h.
\end{aligned}
\end{equation}
The load is integrated over $\Omega_h$, as in computations,
which is why $\mathbf f$ is given on $N$;
any $L^2$ extension of the load from $\Omega$ to $N$ can be used.

Throughout \cref{sec:consistency,sec:strang},
we assume \cref{ass:maps,ass:stability}
and consider mesh sizes $h\le h_0$,
where the threshold $h_0>0$ depends only on $\Omega$, $\fla\beta$,
and the constants in \cref{ass:maps}
(see \cref{rem:threshold-h0} for the explicit conditions).
For $h\le h_0$, \cref{thm:infsup-comparison} gives $\beta_h\ge\fla\beta/2$,
while \cref{ass:maps}(b) ensures $\|D\Phi_h-I\|_{L^\infty(\Omega_h)}\le\frac12$,
so that $\Phi_h$ transports the Poincar\'e inequality
from $\Omega$ to $\Omega_h$ with a constant independent of $h$.
Consequently, problem \eqref{eq:discrete-problem}
is uniformly well posed~\cite{boffi2013mixed}:
for bounded linear functionals $\ell_1$ on $\mathrm U_h$
and $\ell_2$ on $\mathrm P_h$,
the solution $(\mathbf z_h,s_h)\in\mathrm U_h\times\mathrm P_h$ of
$a_{\Omega_h}(\mathbf z_h,\mathbf v_h)+b_{\Omega_h}(\mathbf v_h,s_h)
=\ell_1(\mathbf v_h)$
and $b_{\Omega_h}(\mathbf z_h,q_h)=\ell_2(q_h)$
for all $(\mathbf v_h,q_h)\in\mathrm U_h\times\mathrm P_h$ satisfies
\begin{equation}\label{eq:discrete-stability}
\|\mathbf z_h\|_{1,\Omega_h}+\|s_h\|_{0,\Omega_h}
\le C\Bigl(\sup_{\mathbf v_h\in\mathrm U_h}
\frac{\ell_1(\mathbf v_h)}{\|\mathbf v_h\|_{1,\Omega_h}}
+\sup_{q_h\in\mathrm P_h}
\frac{\ell_2(q_h)}{\|q_h\|_{0,\Omega_h}}\Bigr).
\end{equation}

The lifts $(\mathbf u^\sharp,p^\sharp)$ do not satisfy the discrete equations,
because $\Phi_h$ changes derivatives and volume elements,
and because the load in \eqref{eq:discrete-problem} is $\mathbf f$
instead of $\mathbf f^\sharp$.
To measure the first effect, define elementwise on $\Omega_h$
\begin{equation}\label{eq:geometric-matrices}
B_h:=(D\Phi_h)^{-1},
\qquad
J_h:=\det D\Phi_h,
\qquad
M_h:=J_hB_hB_h^T.
\end{equation}
Since $\|D\Phi_h-I\|_{L^\infty(\Omega_h)}\le\frac12$ for $h\le h_0$,
\cref{ass:maps}(b) and standard bounds for determinants and matrix inverses
imply
\begin{equation}\label{eq:geometric-matrix-bounds}
\|B_h-I\|_{L^\infty(\Omega_h)}
+\|J_h-1\|_{L^\infty(\Omega_h)}
+\|M_h-I\|_{L^\infty(\Omega_h)}
\le Ch^g.
\end{equation}
For $\mathbf v\in[H^1_0(\Omega_h)]^d$ and $q\in L^2(\Omega_h)$,
we define the residuals
\begin{equation}\label{eq:residuals}
\mathcal E_1(\mathbf v)
:=a_{\Omega_h}(\mathbf u^\sharp,\mathbf v)
+b_{\Omega_h}(\mathbf v,p^\sharp)
-(\mathbf f^\sharp,\mathbf v)_{\Omega_h},
\qquad
\mathcal E_2(q):=b_{\Omega_h}(\mathbf u^\sharp,q);
\end{equation}
the load difference $(\mathbf f^\sharp-\mathbf f,\mathbf v)_{\Omega_h}$
is treated separately in \cref{lem:load}.

By \cref{ass:maps}(c), the differences in \eqref{eq:geometric-matrix-bounds}
vanish outside the layer of boundary elements
\[
\Layer:=\bigcup\bigl\{K\in\mathcal T_h:
\overline K\cap\partial\Omega_h\ne\varnothing\bigr\}.
\]
For $\delta>0$, let
$S_\delta:=\{x\in\Omega:\operatorname{dist}(x,\partial\Omega)<\delta\}$.
Every element has diameter at most $Ch$ by \cref{ass:maps}(a),
and $\Phi_h$ maps $\partial\Omega_h$ onto $\partial\Omega$
while moving points by at most $Ch^{g+1}$.
Hence every point of $\Phi_h(\Layer)$
lies within distance $Ch$ of $\partial\Omega$.
Moreover, for $y\in\Omega\setminus\Omega_h$,
the segment from $\Phi_h^{-1}(y)\in\Omega_h$ to $y$
meets $\partial\Omega_h$ at a point $z$, so that
$\operatorname{dist}(y,\partial\Omega)\le|y-z|+|z-\Phi_h(z)|\le Ch^{g+1}$.
Since $|S_\delta|\le C\delta$, we conclude that
\begin{equation}\label{eq:layer}
\Phi_h(\Layer)\subset S_{Ch},
\qquad
\Omega\setminus\Omega_h\subset S_{Ch^{g+1}},
\qquad
|\Layer|\le Ch .
\end{equation}

Two estimates on such strips are used.
First, there are $\delta_0,C>0$, depending only on $\Omega$,
such that functions with zero trace satisfy
\begin{equation}\label{eq:one-sided-strip-H10}
\|w\|_{0,S_\delta}\le C\delta\|\nabla w\|_{0,\Omega}
\qquad\forall w\in H^1_0(\Omega),\quad 0<\delta\le\delta_0 .
\end{equation}
Indeed, on Lipschitz graph charts,
the fundamental theorem of calculus and the Cauchy--Schwarz inequality
along vertical segments give
$\|w\|_{0,S_\delta}^2
\le C\delta\|w\|_{0,\partial\Omega}^2+C\delta^2\|\nabla w\|_{0,\Omega}^2$
for $w\in H^1(\Omega)$;
see also \cite[Thm.~8.3]{kashiwabara2016penalty}.
Second, the velocity gradient and the pressure of the Stokes problem
are small on strips.

\begin{lemma}[Boundary strip estimate
{\cite[Lemma~3.5]{xu2017convergence}}]
\label{lem:stokes-strip}
Let $(\mathbf u,p)$ solve \eqref{eq:continuous-problem}.
There are $\delta_0,C>0$, depending only on $\Omega$, such that
\begin{equation}\label{eq:stokes-strip}
\|\nabla\mathbf u\|_{0,S_\delta}+\|p\|_{0,S_\delta}
\le C\delta^{1/2}\|\mathbf f\|_{0,\Omega},
\qquad 0<\delta\le\delta_0 .
\end{equation}
\end{lemma}

This estimate is the constant-coefficient, divergence-free,
homogeneous Dirichlet case of~\cite[Lemma~3.5]{xu2017convergence},
which holds on bounded Lipschitz domains in every dimension $d\ge2$.
If $(\mathbf u,p)$ additionally satisfies
$\|\mathbf u\|_{2,\Omega}+\|p\|_{1,\Omega}\le C\|\mathbf f\|_{0,\Omega}$,
then \eqref{eq:stokes-strip} also follows
from the above inequality in $H^1(\Omega)$
and the trace theorem for $\nabla\mathbf u$ and $p$.

To compare functions on $\Omega_h$ with their compositions under $\Phi_h$
when treating the load mismatch and solution extensions,
we state a perturbation bound in $L^2(\Omega_h)$.

\begin{lemma}[Composition with $\Phi_h$]
\label{lem:composition}
For every $w\in H^1(N)$,
\begin{equation}\label{eq:composition-bound}
\|w\circ\Phi_h-w\|_{0,\Omega_h}\le Ch^{g+1}\|\nabla w\|_{0,N}.
\end{equation}
\end{lemma}

\begin{proof}
Let $T_t:=(1-t)I+t\Phi_h$ for $0\le t\le1$.
The ball $N$ is convex and contains $\Omega_h$ and $\Phi_h(\Omega_h)=\Omega$,
so that $T_t(\Omega_h)\subset N$.
For a bounded Lipschitz domain,
any $y,y'\in\Omega$ are joined by a path in $\Omega$
of length at most $c_\Omega|y-y'|$,
where $c_\Omega\ge1$ depends only on $\Omega$.
On $\Omega$, $T_t\circ\Phi_h^{-1}=I+(1-t)(\Phi_h^{-1}-I)$;
by \cref{ass:maps}(b) and the choice of $h_0$ (\cref{rem:threshold-h0}),
$\|D(\Phi_h^{-1}-I)\|_{L^\infty(\Omega)}\le(2c_\Omega)^{-1}$, whence
$$|(\Phi_h^{-1}-I)(y)-(\Phi_h^{-1}-I)(y')|\le\frac12|y-y'|.$$
Thus $T_t\circ\Phi_h^{-1}$, and hence $T_t$,
is bi-Lipschitz uniformly in $t$ and $h$.
For smooth $w$,
\[
w(\Phi_h(x))-w(x)=\int_0^1\nabla w(T_t(x))\cdot(\Phi_h(x)-x)\,dt .
\]
Changing variables under $T_t$ gives
$\|\nabla w\circ T_t\|_{0,\Omega_h}\le C\|\nabla w\|_{0,N}$ uniformly in $t$.
Minkowski's inequality, \cref{ass:maps}(b), and density prove
\eqref{eq:composition-bound}.
\end{proof}

\begin{remark}[Mesh size threshold $h_0$]
\label{rem:threshold-h0}
Throughout \cref{sec:consistency,sec:strang},
the threshold $h_0>0$ is chosen such that, for all $h\le h_0$,
$Ch\le\fla\beta/2$ in \eqref{eq:infsup-comparison},
the bound $Ch^g$ in \cref{ass:maps}(b) does not exceed $(4c_\Omega)^{-1}$,
with $c_\Omega$ from the proof of \cref{lem:composition}
(ensuring $\|D\Phi_h-I\|_{L^\infty(\Omega_h)}\le\frac12$ and
$\|D(\Phi_h^{-1}-I)\|_{L^\infty(\Omega)}\le(2c_\Omega)^{-1}$),
and the strip widths $Ch$ and $Ch^{g+1}$ in \eqref{eq:layer}
are at most $\delta_0$ in \eqref{eq:one-sided-strip-H10}
and \cref{lem:stokes-strip}.
Hence $h_0$ depends only on $\Omega$, $\fla\beta$,
and the constants in \cref{ass:maps}.
\end{remark}

Combining \eqref{eq:geometric-matrix-bounds} and \eqref{eq:layer}
with the strip estimates \eqref{eq:one-sided-strip-H10}
and \eqref{eq:stokes-strip},
we next bound the geometric residuals in \eqref{eq:residuals}.

\begin{lemma}[Geometric consistency]
\label{lem:geometry-consistency}
Let $(\mathbf u,p)$ solve \eqref{eq:continuous-problem}.
Then, for all $\mathbf v\in[H^1_0(\Omega_h)]^d$ and $q\in L^2(\Omega_h)$,
\begin{align}
|\mathcal E_1(\mathbf v)|
&\le Ch^{g+1/2}\|\mathbf f\|_{0,\Omega}\|\mathbf v\|_{1,\Omega_h},
\label{eq:layer-residual-one}\\
|\mathcal E_2(q)|
&\le Ch^{g+1/2}\|\mathbf f\|_{0,\Omega}\|q\|_{0,\Omega_h}.
\label{eq:layer-residual-two}
\end{align}
\end{lemma}

\begin{proof}
Since $\Phi_h(\partial\Omega_h)=\partial\Omega$,
the lift $\mathbf v^\flat\in[H^1_0(\Omega)]^d$
is admissible in \eqref{eq:continuous-problem}.
Changing variables gives
\[
\int_{\Omega_h}(\nabla\mathbf u^\sharp B_h):
(\nabla\mathbf vB_h)J_h\,dx
-\int_{\Omega_h}(p\circ\Phi_h)
\operatorname{tr}(\nabla\mathbf vB_h)J_h\,dx
-\int_{\Omega_h}\mathbf f^\sharp\!\cdot\!\mathbf vJ_h\,dx=0.
\]
The constant in $p^\sharp$ does not contribute to $\mathcal E_1$
because $b_{\Omega_h}(\mathbf v,1)=0$.
Subtracting this identity from $\mathcal E_1(\mathbf v)$ yields
\begin{align*}
\mathcal E_1(\mathbf v)
={}&\int_{\Omega_h}(I-M_h)_{j\ell}
(\nabla\mathbf u^\sharp)_{ij}(\nabla\mathbf v)_{i\ell}\,dx\\
&+\int_{\Omega_h}(p\circ\Phi_h)\,
\nabla\mathbf v:(J_hB_h^T-I)\,dx
-\int_{\Omega_h}\mathbf f^\sharp\!\cdot\!\mathbf v\,(1-J_h)\,dx.
\end{align*}
Similarly, the incompressibility constraint gives
$\nabla\!\cdot\mathbf u^\sharp=\nabla\mathbf u^\sharp:(I-B_h^T)$.
All matrix and determinant differences vanish outside $\Layer$.
Therefore, \eqref{eq:geometric-matrix-bounds}
and the Cauchy--Schwarz inequality give
\begin{align}
|\mathcal E_1(\mathbf v)|
&\le Ch^g\Big[
\bigl(\|\nabla\mathbf u^\sharp\|_{0,\Layer}
+\|p\circ\Phi_h\|_{0,\Layer}\bigr)
\|\nabla\mathbf v\|_{0,\Layer}
+\|\mathbf f^\sharp\|_{0,\Layer}\|\mathbf v\|_{0,\Layer}
\Big],\label{eq:master-residual-one}\\
|\mathcal E_2(q)|
&\le Ch^g\|\nabla\mathbf u^\sharp\|_{0,\Layer}
\|q\|_{0,\Layer}.
\label{eq:master-residual-two}
\end{align}
We bound the norms over $\Layer$.
Changing variables under $\Phi_h$
and using $\Phi_h(\Layer)\subset S_{Ch}$ and \cref{lem:stokes-strip},
we obtain
\begin{equation}\label{eq:layer-solution-bounds}
\|\nabla\mathbf u^\sharp\|_{0,\Layer}
+\|p\circ\Phi_h\|_{0,\Layer}
\le C\bigl(\|\nabla\mathbf u\|_{0,S_{Ch}}+\|p\|_{0,S_{Ch}}\bigr)
\le Ch^{1/2}\|\mathbf f\|_{0,\Omega}.
\end{equation}
Changing variables under $\Phi_h$
and applying \eqref{eq:one-sided-strip-H10}
to $\mathbf v^\flat\in[H^1_0(\Omega)]^d$ give
\begin{equation}\label{eq:layer-test-bound}
\|\mathbf v\|_{0,\Layer}
\le C\|\mathbf v^\flat\|_{0,S_{Ch}}
\le Ch\|\nabla\mathbf v^\flat\|_{0,\Omega}
\le Ch\|\mathbf v\|_{1,\Omega_h}.
\end{equation}
Substituting \eqref{eq:layer-solution-bounds}, \eqref{eq:layer-test-bound},
and $\|\mathbf f^\sharp\|_{0,\Layer}\le C\|\mathbf f\|_{0,\Omega}$
into \eqref{eq:master-residual-one}--\eqref{eq:master-residual-two}
proves \eqref{eq:layer-residual-one}--\eqref{eq:layer-residual-two}.
\end{proof}

Without \cref{ass:maps}(c), the norms in
\eqref{eq:master-residual-one}--\eqref{eq:master-residual-two}
are taken over $\Omega_h$,
and the residuals are only of order $h^g$.
Because the discrete problem \eqref{eq:discrete-problem} integrates
$\mathbf f$ rather than $\mathbf f^\sharp$ over $\Omega_h$,
it remains to control the resulting load discrepancy.

\begin{lemma}[Load]
\label{lem:load}
For all $\mathbf v\in[H^1_0(\Omega_h)]^d$,
\begin{equation}\label{eq:load-perturbation}
|(\mathbf f^\sharp-\mathbf f,\mathbf v)_{\Omega_h}|
\le Ch^{g+1}\|\mathbf f\|_{0,N}\|\mathbf v\|_{1,\Omega_h}.
\end{equation}
\end{lemma}

\begin{proof}
We extend $\mathbf v^\flat\in[H^1_0(\Omega)]^d$ by zero to $N$.
Changing variables in
$(\mathbf f^\sharp,\mathbf v)_{\Omega_h}
=(\mathbf f,\mathbf v^\flat/(J_h\circ\Phi_h^{-1}))_\Omega$
and splitting $(\mathbf f,\mathbf v^\flat)_\Omega$
into the contributions of $\Omega\setminus\Omega_h$ and $\Omega\cap\Omega_h$
give
\[
(\mathbf f^\sharp-\mathbf f,\mathbf v)_{\Omega_h}
=\Bigl(\mathbf f,
\Bigl(\frac1{J_h\circ\Phi_h^{-1}}-1\Bigr)\mathbf v^\flat\Bigr)_{\Omega}
+(\mathbf f,\mathbf v^\flat)_{\Omega\setminus\Omega_h}
+(\mathbf f,\mathbf v^\flat-\mathbf v)_{\Omega_h}.
\]
By \eqref{eq:geometric-matrix-bounds},
$\|(J_h\circ\Phi_h^{-1})^{-1}-1\|_{L^\infty(\Omega)}\le Ch^g$,
and this factor vanishes outside $\Phi_h(\Layer)$.
With \eqref{eq:layer} and $h\le h_0$,
applying \eqref{eq:one-sided-strip-H10} with $\delta=Ch$ to the first term
and $\delta=Ch^{g+1}$ to the second yields
\[
\Bigl|\Bigl(\mathbf f,
\Bigl(\frac1{J_h\circ\Phi_h^{-1}}-1\Bigr)\mathbf v^\flat\Bigr)_{\Omega}\Bigr|
+\bigl|(\mathbf f,\mathbf v^\flat)_{\Omega\setminus\Omega_h}\bigr|
\le Ch^{g+1}\|\mathbf f\|_{0,\Omega}\|\nabla\mathbf v^\flat\|_{0,\Omega}.
\]
In the third term, $\mathbf v=\mathbf v^\flat\circ\Phi_h$ on $\Omega_h$,
and \cref{lem:composition} with $w=\mathbf v^\flat$ gives
$\|\mathbf v^\flat-\mathbf v\|_{0,\Omega_h}
\le Ch^{g+1}\|\nabla\mathbf v^\flat\|_{0,\Omega}$.
Since $\|\nabla\mathbf v^\flat\|_{0,\Omega}\le C\|\mathbf v\|_{1,\Omega_h}$,
this proves \eqref{eq:load-perturbation}.
\end{proof}

\subsection{Error estimates}
\label{sec:strang}

For $(\mathbf v,q)\in[H^1_0(\Omega)]^d\times L^2_0(\Omega)$, let
\begin{equation}\label{eq:best-approximation}
\mathcal A_h(\mathbf v,q)
:=\inf_{\mathbf v_h\in\mathrm U_h}
\|\mathbf v^\sharp-\mathbf v_h\|_{1,\Omega_h}
+\inf_{q_h\in\mathrm P_h}\|q^\sharp-q_h\|_{0,\Omega_h}
\end{equation}
denote the best-approximation error of the lifted pair.

\begin{theorem}[Energy estimate]
\label{thm:abstract-strang}
Let \cref{ass:maps,ass:stability} hold, let $h\le h_0$,
and let $(\mathbf u,p)$ and $(\mathbf u_h,p_h)$ solve
\eqref{eq:continuous-problem} and \eqref{eq:discrete-problem}.
Then
\begin{equation}\label{eq:parametric-error}
\|\mathbf u^\sharp-\mathbf u_h\|_{1,\Omega_h}
+\|p^\sharp-p_h\|_{0,\Omega_h}
\le C\bigl(\mathcal A_h(\mathbf u,p)
+h^{g+1/2}\|\mathbf f\|_{0,N}\bigr).
\end{equation}
\end{theorem}

\begin{proof}
Let $(\mathbf w_h,r_h)\in\mathrm U_h\times\mathrm P_h$.
Subtracting \eqref{eq:discrete-problem}
from the definition \eqref{eq:residuals} of the residuals
gives the error equations
\begin{equation}\label{eq:error-equations}
\begin{aligned}
a_{\Omega_h}(\mathbf u^\sharp-\mathbf u_h,\mathbf v_h)
+b_{\Omega_h}(\mathbf v_h,p^\sharp-p_h)
&=\mathcal E_1(\mathbf v_h)
+(\mathbf f^\sharp-\mathbf f,\mathbf v_h)_{\Omega_h}
&&\forall\mathbf v_h\in\mathrm U_h,\\
b_{\Omega_h}(\mathbf u^\sharp-\mathbf u_h,q_h)
&=\mathcal E_2(q_h)
&&\forall q_h\in\mathrm P_h.
\end{aligned}
\end{equation}
Hence $(\mathbf u_h-\mathbf w_h,p_h-r_h)\in\mathrm U_h\times\mathrm P_h$
solves the discrete saddle-point problem with the functionals
\begin{align*}
\ell_1(\mathbf v_h)
&:=a_{\Omega_h}(\mathbf u^\sharp-\mathbf w_h,\mathbf v_h)
+b_{\Omega_h}(\mathbf v_h,p^\sharp-r_h)
-\mathcal E_1(\mathbf v_h)
-(\mathbf f^\sharp-\mathbf f,\mathbf v_h)_{\Omega_h},\\
\ell_2(q_h)
&:=b_{\Omega_h}(\mathbf u^\sharp-\mathbf w_h,q_h)-\mathcal E_2(q_h).
\end{align*}
The stability estimate \eqref{eq:discrete-stability},
the continuity of the forms,
and \cref{lem:geometry-consistency,lem:load} give
\[
\|\mathbf u_h-\mathbf w_h\|_{1,\Omega_h}+\|p_h-r_h\|_{0,\Omega_h}
\le C\bigl(\|\mathbf u^\sharp-\mathbf w_h\|_{1,\Omega_h}
+\|p^\sharp-r_h\|_{0,\Omega_h}
+h^{g+1/2}\|\mathbf f\|_{0,N}\bigr).
\]
The triangle inequality and the infimum over $(\mathbf w_h,r_h)$ prove
\eqref{eq:parametric-error}.
\end{proof}

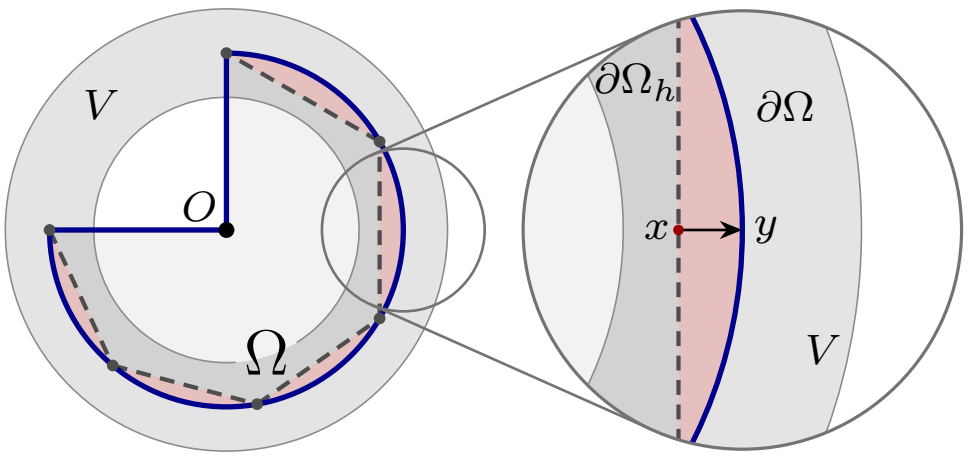
\begin{figure}[htbp]
\centering
\colorlet{sectorBoundary}{blue!55!black}
\colorlet{sectorMesh}{gray!60!black}
\colorlet{sectorAccent}{red!60!black}
\def\sectorVinner{0.75}
\def\sectorVouter{1.25}
\def\sectorangles{180,230,280,330,390,450}
\def\sectorchords{180/230,230/280,280/330,330/390,390/450}
\newcommand{\sectorscene}{%
  \fill[sectorMesh!15] (0,0) circle[radius=\sectorVouter];
  \fill[white] (0,0) circle[radius=\sectorVinner];
  \begin{scope}
    \clip (0,0) -- (180:1) arc[start angle=180,end angle=450,radius=1]
      -- cycle;
    \fill[sectorMesh!25] (0,0) circle[radius=\sectorVouter];
    \fill[black!5] (0,0) circle[radius=\sectorVinner];
  \end{scope}
  \draw[sectorMesh!65,line width=.3pt]
    (302:\sectorVinner) arc[start angle=302,end angle=634,radius=\sectorVinner]
    (0,0) circle[radius=\sectorVouter];
  \foreach \a/\b in \sectorchords
    \fill[sectorAccent!25] (\a:1) arc[start angle=\a,end angle=\b,radius=1] -- cycle;
  \foreach \a/\b in \sectorchords
    \draw[sectorMesh,line width=.8pt,dash pattern=on 2.8pt off 1.8pt]
      (\a:1) -- (\b:1);
  \draw[sectorBoundary,line width=1pt,line join=round] (0,0) -- (180:1)
    arc[start angle=180,end angle=450,radius=1] -- cycle;
  \foreach \a in \sectorangles \fill[sectorMesh] (\a:1) circle[radius=1.1pt];
}
\begin{minipage}[c]{0.53\linewidth}
\centering
\begin{tikzpicture}[font=\footnotesize]
  \def\secU{1.17}    
  \def\secRL{1.45}   
  \def\secRho{0.46} 
  \pgfmathsetmacro{\secUZ}{\secRL/\secRho}
  \pgfmathsetmacro{\secXL}{\sectorVouter*\secU+0.5+\secRL}
  \pgfmathsetmacro{\secTan}{90+asin((\secRL-\secRho*\secU)/(\secXL-\secU))}
  \begin{scope}[x=\secU cm,y=\secU cm]
    \sectorscene
    \fill (0,0) circle[radius=1.5pt];
    \node[anchor=south east,inner sep=1.5pt] at (0,0) {$O$};
    \node[font=\large] at (288:{\sectorVinner-0.02}) {$\Omega$};
    \node at (135:1) {$V$};
    \draw[black!55,line width=.5pt] (1,0) circle[radius=\secRho];
  \end{scope}
  \draw[black!55,line width=.5pt]
    ($(\secU cm,0)+(\secTan:\secRho*\secU cm)$) -- ($(\secXL cm,0)+(\secTan:\secRL cm)$)
    ($(\secU cm,0)+(-\secTan:\secRho*\secU cm)$) -- ($(\secXL cm,0)+(-\secTan:\secRL cm)$);
  \begin{scope}[shift={(\secXL cm,0cm)}]
    \begin{scope}[x=\secUZ cm,y=\secUZ cm,shift={(-\secUZ cm,0cm)}]
      \begin{scope}
        \clip (1,0) circle[radius=\secRho];
        \sectorscene
      \end{scope}
      \pgfmathsetmacro{\secXm}{cos(30)}
      \draw[-{Stealth[length=1.5mm,width=1.2mm]},line width=.5pt]
        (\secXm,0) -- (1,0);
      \fill[sectorAccent] (\secXm,0) circle[radius=1pt];
      \node[anchor=east,inner sep=1.5pt] at (\secXm,0) {$x$};
      \node[anchor=west,inner sep=2pt] at (1,0) {$y$};
      \node at (0.778,0.31) {$\partial\Omega_h$};
      \node at (1.09,0.26) {$\partial\Omega$};
      \node at (1.17,-0.25) {$V$};
    \end{scope}
    \draw[black!55,line width=.6pt] (0,0) circle[radius=\secRL cm];
  \end{scope}
\end{tikzpicture}
\end{minipage}\hfill
\begin{minipage}[c]{0.44\linewidth}
\caption{A three-quarter disk $\Omega$
with the chordal part of $\partial\Omega_h$ dashed.
At the reentrant corner $O$,
the solution is in general not $H^2\times H^1$ regular.
The map $\Phi_h$ moves only points near the arc,
such as $x$ with image $y=\Phi_h(x)$ in the magnified view.
\Cref{cor:computed} requires $H^2\times H^1$ regularity of the extensions
only on the annulus $V$ (shaded) around the arc, which excludes $O$.}
\label{fig:sector-extension}
\end{minipage}
\end{figure}

By the change of variables $y=\Phi_h(x)$,
the left-hand side of \eqref{eq:parametric-error} is equivalent,
uniformly in $h$, to
$\|\mathbf u-\mathbf u_h^\flat\|_{1,\Omega}
+\inf_{c\in\mathbb R}\|p-p_h\circ\Phi_h^{-1}-c\|_{0,\Omega}$,
the error of the discrete solution transported to $\Omega$.
For comparison with extensions directly on $\Omega_h$,
higher regularity is needed only near the points displaced by $\Phi_h$
and their images (\cref{fig:sector-extension}).

\begin{corollary}[Comparison with extensions]
\label{cor:computed}
In addition to the hypotheses of \cref{thm:abstract-strang},
let $V\subset N$ be an $h$-independent open set
such that $\{x\in\Omega_h:\Phi_h(x)\ne x\}$ and its image under $\Phi_h$
are contained in an $h$-independent compact subset of $V$.
Let $\mathbf u\in[H^1(N)]^d$ and $p\in L^2(N)$ also denote
extensions of the solution
satisfying $\mathbf u|_V\in[H^2(V)]^d$ and $p|_V\in H^1(V)$.
Then
\begin{equation}\label{eq:computed-error}
\begin{aligned}
&\|\mathbf u-\mathbf u_h\|_{1,\Omega_h}
+\inf_{c\in\mathbb R}\|p-p_h-c\|_{0,\Omega_h}\\
&\quad\le C\bigl(\mathcal A_h(\mathbf u,p)
+h^{g+1/2}\|\mathbf f\|_{0,N}
+h^{g+1}(\|\mathbf u\|_{2,V}+\|p\|_{1,V})\bigr),
\end{aligned}
\end{equation}
where $C$ depends also on $V$ and on this subset.
\end{corollary}

The smooth manufactured solutions in \cref{sec:numerics} allow $V=N$,
with the compact subset $\overline\Omega\cup\overline{\cup_h\Omega_h}$.

\begin{proof}
Fix an $h$-independent $\chi\in C_c^\infty(V)$
equal to one on the compact subset $K\subset V$.
At each displaced point $x$, both $x$ and $\Phi_h(x)$ lie in $K$.
Elsewhere $\Phi_h(x)=x$.
Thus every function $w$ on $N$ satisfies
$w\circ\Phi_h-w=(\chi w)\circ\Phi_h-\chi w$ on $\Omega_h$.
Since $\chi\mathbf u\in[H^2(N)]^d$ and $\chi p\in H^1(N)$,
\cref{lem:composition},
applied to the components of $\chi\mathbf u$, $\chi\nabla\mathbf u$,
and to $\chi p$, gives
\begin{equation}\label{eq:extension-composition}
\begin{aligned}
&\|\mathbf u\circ\Phi_h-\mathbf u\|_{0,\Omega_h}
+\|(\nabla\mathbf u)\circ\Phi_h-\nabla\mathbf u\|_{0,\Omega_h}
+\|p\circ\Phi_h-p\|_{0,\Omega_h}\\
&\quad\le Ch^{g+1}\bigl(\|\mathbf u\|_{2,V}+\|p\|_{1,V}\bigr).
\end{aligned}
\end{equation}
By the chain rule,
\[
\nabla\mathbf u^\sharp-\nabla\mathbf u
=\bigl[(\nabla\mathbf u)\circ\Phi_h-\nabla\mathbf u\bigr]
+\bigl[(\nabla\mathbf u)\circ\Phi_h\bigr](D\Phi_h-I).
\]
The last term vanishes outside $\Layer$,
and $(\nabla\mathbf u)\circ\Phi_h=\nabla\mathbf u^\sharp B_h$.
Hence \cref{ass:maps}(b) and \eqref{eq:layer-solution-bounds}
bound its norm by
$Ch^g\|\nabla\mathbf u^\sharp\|_{0,\Layer}
\le Ch^{g+1/2}\|\mathbf f\|_{0,\Omega}$.
Together with \eqref{eq:extension-composition}, this gives
\begin{equation}\label{eq:lift-error}
\|\mathbf u-\mathbf u^\sharp\|_{1,\Omega_h}
\le Ch^{g+1}\|\mathbf u\|_{2,V}+Ch^{g+1/2}\|\mathbf f\|_{0,\Omega}.
\end{equation}
Since $p^\sharp-p\circ\Phi_h$ is constant,
\eqref{eq:extension-composition} also gives
$\inf_{c\in\mathbb R}\|p-p^\sharp-c\|_{0,\Omega_h}
\le Ch^{g+1}\|p\|_{1,V}$.
The triangle inequality and \cref{thm:abstract-strang} prove
\eqref{eq:computed-error}.
\end{proof}

\begin{remark}[Boundary singularities]
\label{rem:extension-regularity}
Suppose $\partial\Omega$ is $C^{1,1}$ except on a closed set $\Sigma$,
where $H^2\times H^1$ regularity may fail.
If $\Phi_h$ equals the identity on a fixed neighborhood of $\Sigma$,
the displaced points and their images stay a positive distance from $\Sigma$
for small $h$ by \cref{ass:maps}(b).
For example, on a polyhedron with a smooth bump inside one face,
$\Phi_h$ can be chosen to move points only near the bump.
Local Stokes regularity and Sobolev extension then bound
both geometric terms in \eqref{eq:computed-error}
by $Ch^{g+1/2}\|\mathbf f\|_{0,N}$ on all of $\Omega_h$.

If $\Phi_h$ also moves points near $\Sigma$,
the same geometric rate holds when the error is measured
more than a fixed distance $\rho>0$ from $\Sigma$.
For small $h$,
the images of these points remain at least $\rho/2$ from $\Sigma$,
so the cutoff argument in \cref{cor:computed} applies.
The constant may depend on $\rho$,
and the best-approximation error is still global.
To include points arbitrarily close to $\Sigma$,
assume the solution has extensions $\mathbf u\in[H^{1+s}(N)]^d$
and $p\in H^s(N)$ for some $0<s<1$.
Then \eqref{eq:computed-error} holds on all of $\Omega_h$
with the extension term replaced by
$C_s h^{(g+1)s}(\|\mathbf u\|_{1+s,N}+\|p\|_{s,N})$.
This follows by interpolating the $L^2$ bound for $w\mapsto w\circ\Phi_h-w$
with \eqref{eq:composition-bound}
and applying the result to $\mathbf u$, $\nabla\mathbf u$, and $p$.
\end{remark}

The order of $\mathcal A_h(\mathbf u,p)$ still depends
on the regularity of the solution and the polynomial degrees.

\begin{corollary}[Rates]
\label{cor:rates}
Under the hypotheses of \cref{thm:abstract-strang}, suppose that
$\mathcal A_h(\mathbf u,p)\le C(h^{r_u}+h^{r_p})$ for some $r_u,r_p>0$.
Then the left-hand side of \eqref{eq:parametric-error} is
$\mathcal O(h^{r_u}+h^{r_p}+h^{g+1/2})$,
and so is the left-hand side of \eqref{eq:computed-error}
under the hypotheses of \cref{cor:computed}.
\end{corollary}

For Hood--Taylor pairs of degree $k$ on Lenoir meshes
with element maps of degree $k$,
we have $r_u=r_p=g=k$
if $\mathbf u\in[H^{k+1}(\Omega)]^d$ and $p\in H^k(\Omega)$,
and the rate is the optimal $h^k$ (\cref{thm:concrete-order-k}).
On straight-sided meshes, $g=1$
and the guaranteed rate is $h^{3/2}$ for every degree $k\ge2$
(\cref{sec:regimes}).

The geometric term improves by another half order in the velocity $L^2$ norm.
The duality argument requires an approximation property of the spaces
for the dual problem.

\begin{theorem}[Velocity $L^2$ estimate]
\label{thm:velocity-l2}
Let \cref{ass:maps,ass:stability} hold and $h\le h_0$.
Suppose that there are $s\in[\frac12,1]$ and $C>0$ such that,
for every $\mathbf g\in[L^2(\Omega)]^d$,
the solution $(\mathbf w,r)$ of \eqref{eq:continuous-problem}
with load $\mathbf g$ satisfies
\begin{equation}\label{eq:dual-approximation}
\mathcal A_h(\mathbf w,r)\le Ch^s\|\mathbf g\|_{0,\Omega}.
\end{equation}
Then
\begin{equation}\label{eq:velocity-l2-remark}
\|\mathbf u^\sharp-\mathbf u_h\|_{0,\Omega_h}
\le C\bigl(h^s\mathcal A_h(\mathbf u,p)
+h^{g+1}\|\mathbf f\|_{0,N}\bigr).
\end{equation}
Moreover, for every extension $\mathbf u\in[H^1(N)]^d$ of the velocity,
$\|\mathbf u-\mathbf u_h\|_{0,\Omega_h}$ satisfies the same bound
up to the additional term $Ch^{g+1}\|\nabla\mathbf u\|_{0,N}$.
\end{theorem}

\begin{remark}[Dual approximation]
\label{rem:dual-approximation}
Suppose that the dual problem is $H^2\times H^1$ regular,
\begin{equation}\label{eq:dual-regularity}
\|\mathbf w\|_{2,\Omega}+\|r\|_{1,\Omega}\le C\|\mathbf g\|_{0,\Omega},
\end{equation}
as on bounded $C^{1,1}$ domains
\cite{amrouche1994decomposition,girault1986finite},
and that the spaces are first-order accurate,
\begin{equation}\label{eq:first-order-approximation}
\mathcal A_h(\mathbf w,r)
\le Ch\bigl(\|\mathbf w\|_{2,\Omega}+\|r\|_{1,\Omega}\bigr).
\end{equation}
Then \eqref{eq:dual-approximation} holds with $s=1$,
and with the rates of \cref{cor:rates}
the right-hand side of \eqref{eq:velocity-l2-remark} is
$\mathcal O(h^{r_u+1}+h^{r_p+1}+h^{g+1})$.
Without \eqref{eq:dual-regularity},
property \eqref{eq:dual-approximation} has to be verified
for the spaces at hand;
the geometric term $h^{g+1}$ is the same for every $s\ge\frac12$.
\end{remark}

\begin{proof}[Proof of \cref{thm:velocity-l2}]
Set $\mathbf e_h:=\mathbf u^\sharp-\mathbf u_h$ and $\eta_h:=p^\sharp-p_h$.
Let $(\mathbf w,r)$ solve \eqref{eq:continuous-problem}
with the load $\mathbf g:=\mathbf e_h^\flat$,
so that $\mathbf g^\sharp=\mathbf e_h$ and
$\|\mathbf g\|_{0,\Omega}\le C\|\mathbf e_h\|_{0,\Omega_h}$,
and let $\mathcal D_1,\mathcal D_2$ denote the residuals
\eqref{eq:residuals} of $(\mathbf w,r)$ with the load $\mathbf g$.
The definition of $\mathcal D_1$, tested with $\mathbf e_h$, and
$\mathcal D_2(\eta_h)=b_{\Omega_h}(\mathbf w^\sharp,\eta_h)$ give
\[
\|\mathbf e_h\|_{0,\Omega_h}^2
=a_{\Omega_h}(\mathbf e_h,\mathbf w^\sharp)
+b_{\Omega_h}(\mathbf w^\sharp,\eta_h)
+b_{\Omega_h}(\mathbf e_h,r^\sharp)
-\mathcal D_1(\mathbf e_h)-\mathcal D_2(\eta_h).
\]
Let $(\mathbf v_h,q_h)\in\mathrm U_h\times\mathrm P_h$ attain the infima in
$\mathcal A_h(\mathbf w,r)$.
Inserting $(\mathbf v_h,q_h)$
and using the error equations \eqref{eq:error-equations} yields
\begin{equation}\label{eq:duality-identity}
\begin{aligned}
\|\mathbf e_h\|_{0,\Omega_h}^2
={}&a_{\Omega_h}(\mathbf e_h,\mathbf w^\sharp-\mathbf v_h)
+b_{\Omega_h}(\mathbf w^\sharp-\mathbf v_h,\eta_h)
+b_{\Omega_h}(\mathbf e_h,r^\sharp-q_h)\\
&+\mathcal E_1(\mathbf v_h)+\mathcal E_2(q_h)
+(\mathbf f^\sharp-\mathbf f,\mathbf v_h)_{\Omega_h}
-\mathcal D_1(\mathbf e_h)-\mathcal D_2(\eta_h).
\end{aligned}
\end{equation}
We estimate the terms on the right-hand side.
By the continuity of the forms and \eqref{eq:dual-approximation},
the first three terms are bounded by
\[
C\bigl(\|\mathbf e_h\|_{1,\Omega_h}+\|\eta_h\|_{0,\Omega_h}\bigr)
\mathcal A_h(\mathbf w,r)
\le Ch^s\bigl(\|\mathbf e_h\|_{1,\Omega_h}+\|\eta_h\|_{0,\Omega_h}\bigr)
\|\mathbf e_h\|_{0,\Omega_h}.
\]
\Cref{lem:geometry-consistency}, applied to the dual problem, gives
\[
|\mathcal D_1(\mathbf e_h)|+|\mathcal D_2(\eta_h)|
\le Ch^{g+1/2}
\bigl(\|\mathbf e_h\|_{1,\Omega_h}+\|\eta_h\|_{0,\Omega_h}\bigr)
\|\mathbf e_h\|_{0,\Omega_h}.
\]
The remaining terms involve the dual approximants.
The stability of \eqref{eq:continuous-problem} gives
$\|\mathbf w^\sharp\|_{1,\Omega_h}+\|r\circ\Phi_h\|_{0,\Omega_h}
\le C\|\mathbf g\|_{0,\Omega}$,
and \eqref{eq:layer-solution-bounds} holds for $(\mathbf w,r)$
with $\mathbf g$ in place of $\mathbf f$.
Since $r^\sharp$ differs from $r\circ\Phi_h$ by its mean over $\Omega_h$
and $|\Layer|\le Ch$, also
$\|r^\sharp\|_{0,\Layer}\le Ch^{1/2}\|\mathbf g\|_{0,\Omega}$.
With \eqref{eq:dual-approximation} and $s\ge\frac12$, we obtain
\begin{equation}\label{eq:dual-layer-bounds}
\begin{aligned}
\|\mathbf v_h\|_{1,\Omega_h}
&\le\|\mathbf w^\sharp\|_{1,\Omega_h}+\mathcal A_h(\mathbf w,r)
\le C\|\mathbf e_h\|_{0,\Omega_h},\\
\|\nabla\mathbf v_h\|_{0,\Layer}+\|q_h\|_{0,\Layer}
&\le\|\nabla\mathbf w^\sharp\|_{0,\Layer}+\|r^\sharp\|_{0,\Layer}
+\mathcal A_h(\mathbf w,r)\\
&\le Ch^{1/2}\|\mathbf e_h\|_{0,\Omega_h}.
\end{aligned}
\end{equation}
Hence \cref{lem:load} gives
$|(\mathbf f^\sharp-\mathbf f,\mathbf v_h)_{\Omega_h}|
\le Ch^{g+1}\|\mathbf f\|_{0,N}\|\mathbf e_h\|_{0,\Omega_h}$.
For the primal residuals, we insert \eqref{eq:layer-solution-bounds},
\eqref{eq:layer-test-bound} for $\mathbf v_h$,
and \eqref{eq:dual-layer-bounds} into
\eqref{eq:master-residual-one}--\eqref{eq:master-residual-two}:
\[
|\mathcal E_1(\mathbf v_h)|+|\mathcal E_2(q_h)|
\le Ch^g\bigl(h^{1/2}\,h^{1/2}+h\bigr)
\|\mathbf f\|_{0,\Omega}\|\mathbf e_h\|_{0,\Omega_h}
\le Ch^{g+1}\|\mathbf f\|_{0,\Omega}\|\mathbf e_h\|_{0,\Omega_h}.
\]
Collecting these bounds in \eqref{eq:duality-identity}
and dividing by $\|\mathbf e_h\|_{0,\Omega_h}$, we arrive at
\[
\|\mathbf e_h\|_{0,\Omega_h}
\le C\bigl(h^s+h^{g+1/2}\bigr)
\bigl(\|\mathbf e_h\|_{1,\Omega_h}+\|\eta_h\|_{0,\Omega_h}\bigr)
+Ch^{g+1}\|\mathbf f\|_{0,N}.
\]
Bounding $\|\mathbf e_h\|_{1,\Omega_h}+\|\eta_h\|_{0,\Omega_h}$
by \eqref{eq:parametric-error}
and using $h^{g+1/2}\le Ch^s$ and $h^{s}\,h^{g+1/2}\le Ch^{g+1}$
for $\frac12\le s\le1\le g$
yields \eqref{eq:velocity-l2-remark}.
Applying \cref{lem:composition} componentwise
to an extension $\mathbf u\in[H^1(N)]^d$ gives the final assertion.
\end{proof}

\section{Verification of the assumptions}
\label{sec:verification}

We verify \cref{ass:stability} for several pairs on straight meshes
and \cref{ass:maps} for Lenoir meshes,
and we combine them with the results of \cref{sec:analysis}
for Hood--Taylor pairs.

\subsection{Stability on the companion mesh}
\label{sec:stability-verification}

\paragraph{Pairs with a local Fortin operator}
Let $\beta_c(D)$ denote the continuous inf-sup constant of
$[H^1_0(D)]^d\times L^2_0(D)$, defined as in \eqref{eq:infsup-constants}.
Applying the proof of \cref{thm:infsup-comparison} to the full spaces,
in which the suprema are attained as well,
and to $\Phi_h\circ\fla\Psi_h:\fla\Omega_h\to\Omega$,
whose derivative differs from $I$ by $\mathcal O(h)$ under \cref{ass:maps},
yields
\begin{equation}\label{eq:continuous-infsup}
|\beta_c(\fla\Omega_h)-\beta_c(\Omega)|\le Ch,
\end{equation}
in agreement with~\cite[Thm.~4.4]{bernardi2016continuity}.
In the rest of this section,
we restrict the mesh family to mesh sizes
with $Ch\le\beta_c(\Omega)/2$ in \eqref{eq:continuous-infsup},
so that $\beta_c(\fla\Omega_h)\ge\beta_c(\Omega)/2$.
If $\fla\Pi_h:[H^1_0(\fla\Omega_h)]^d\to\fla{\mathrm U}_h$
is a Fortin operator satisfying
$b_{\fla\Omega_h}(\fla\Pi_h\mathbf v-\mathbf v,\fla q_h)=0$
for all $\fla q_h\in\fla{\mathrm P}_h$ and
$\|\fla\Pi_h\mathbf v\|_{1,\fla\Omega_h}\le C_F\|\mathbf v\|_{1,\fla\Omega_h}$,
Fortin's lemma gives $\fla\beta_h\ge\beta_c(\fla\Omega_h)/C_F$.
For local Fortin operators built elementwise or on element patches,
such as for the MINI pair
$[\mathcal P^1+\mathrm{bubble}]^d/\mathcal P^1$~\cite{boffi2013mixed},
$C_F$ depends only on shape regularity;
hence $\fla\beta_h\ge\beta_c(\Omega)/(2C_F)$ holds
uniformly in $h$ and $\fla\Omega_h$,
verifying \cref{ass:stability}
(cf.~\cite[Section~4.3]{eickmann2026trace}).

\paragraph{Hood--Taylor pairs}
For $k\ge2$, the Hood--Taylor pair $\mathcal P^k/\mathcal P^{k-1}$ on
$\fla{\mathcal T}_h$ is
\begin{align*}
\fla{\mathrm U}_h
&:=\bigl\{\fla{\mathbf v}_h\in[H^1_0(\fla\Omega_h)]^d:
  \fla{\mathbf v}_h|_{\fla K}\in[\mathcal P^k(\fla K)]^d
  \ \ \forall\fla K\in\fla{\mathcal T}_h\bigr\},\\
\fla{\mathrm P}_h
&:=\bigl\{\fla q_h\in C^0(\overline{\fla\Omega_h})
  \cap L^2_0(\fla\Omega_h):
  \fla q_h|_{\fla K}\in\mathcal P^{k-1}(\fla K)
  \ \ \forall\fla K\in\fla{\mathcal T}_h\bigr\}.
\end{align*}
We assume the following boundary condition on the mesh,
cf.~\cite{boffi1997three}:
\begin{equation}\label{eq:edge-condition}
\text{each $\fla K\in\fla{\mathcal T}_h$ has $d$ edges not in
$\partial\fla\Omega_h$ with linearly independent tangents.}
\end{equation}
Condition \eqref{eq:edge-condition} holds
whenever every element has an interior vertex,
and also admits elements whose vertices all lie on $\partial\fla\Omega_h$,
such as a triangle with a single boundary edge
near a corner of a piecewise smooth boundary
(cf.~condition (M1) in~\cite{boffi2026piecewise}).

\begin{proposition}[Hood--Taylor pairs]
\label{prop:ht-stability}
Let $d\in\{2,3\}$ and $k\ge2$, and let \eqref{eq:edge-condition} hold.
Then $\fla\beta_h\ge c\,\beta_c(\fla\Omega_h)$ with a constant $c>0$
that depends only on $d$, $k$, and the shape regularity of the meshes.
In particular, \cref{ass:stability} holds if \cref{ass:maps} does.
\end{proposition}

\begin{proof}[Sketch of proof]
We adapt Verf\"urth's argument~\cite{verfurth1984error}
with the edge bubbles of~\cite{boffi1994stability,boffi1997three}.
Let $h_{\mathcal T}|_{\fla K}:=h_K$.
For each edge $E\not\subset\partial\fla\Omega_h$ of length $h_E$,
unit tangent $\mathbf t_E$, and element patch $\omega_E$,
let $b_E\in H^1_0(\omega_E)$ be the product
of the two endpoint barycentric coordinates on each element of $\omega_E$.
For $\fla q_h\in\fla{\mathrm P}_h$,
continuity of $\nabla\fla q_h\cdot\mathbf t_E$ on $\omega_E$
and the single patch weight $h_E^2$ ensure
$\fla{\mathbf v}_h:=\sum_{E\not\subset\partial\fla\Omega_h}
h_E^2 b_E(\nabla\fla q_h\cdot\mathbf t_E)\mathbf t_E\in\fla{\mathrm U}_h$.
By \eqref{eq:edge-condition},
shape regularity ($h_E\sim h_K$ on $\omega_E$),
and elementwise inverse estimates,
testing with $\fla{\mathbf v}_h$ gives
$b_{\fla\Omega_h}(\fla{\mathbf v}_h,\fla q_h)
\ge c_1\|h_{\mathcal T}\nabla\fla q_h\|_{0,\fla\Omega_h}
\|\fla{\mathbf v}_h\|_{1,\fla\Omega_h}$.
Testing also with the Scott--Zhang interpolant
$\mathcal I_h\mathbf w\in\fla{\mathrm U}_h$~\cite{scott1990interpolation}
of a maximizer $\mathbf w\in[H^1_0(\fla\Omega_h)]^d$
in the definition of $\beta_c(\fla\Omega_h)$ for $\fla q_h$
and integrating
$b_{\fla\Omega_h}(\mathbf w-\mathcal I_h\mathbf w,\fla q_h)$ by parts
yields a second bound
in which $\fla\Omega_h$ enters solely through $\beta_c(\fla\Omega_h)$.
Combining both bounds as in~\cite{verfurth1984error}
eliminates $\|h_{\mathcal T}\nabla\fla q_h\|_{0,\fla\Omega_h}$
and proves $\fla\beta_h\ge c\,\beta_c(\fla\Omega_h)$,
whence \eqref{eq:continuous-infsup} gives \cref{ass:stability}.
\end{proof}

\begin{remark}[Comparison with local Fortin constructions]
\label{rem:ht-fortin}
Local Fortin operators for Hood--Taylor pairs are available
for $k=2$ in~\cite{diening2022fortin}
and for $k\ge d$ in~\cite[Prop.~5.24]{eickmann2026trace}
(whose framework also covers the Bernardi--Raugel,
conforming Crouzeix--Raviart, and modified MINI elements),
yielding \cref{ass:stability} via \eqref{eq:continuous-infsup}.
However, those constructions require every element
to contain at least one interior vertex.
Condition \eqref{eq:edge-condition} in \cref{prop:ht-stability} is thus weaker.
\end{remark}

\paragraph{Scott--Vogelius pairs}
Keeping $\fla{\mathrm U}_h$ and letting $\fla{\mathrm P}_h$ consist of
all discontinuous piecewise $\mathcal P^{k-1}$ functions with zero mean
defines the Scott--Vogelius pair
$\mathcal P^k/\mathcal P^{k-1}_{\mathrm{disc}}$.
Singular vertices then create spurious pressure modes,
and the inf-sup constant degenerates
as a vertex approaches a singular configuration \cite{scott1985norm};
see also \cite{guzman2019scottvogelius,grassle2024pressurewired}.
A boundary vertex belonging to exactly two triangles is singular
when its two boundary edges are collinear;
on approximations of a smooth boundary,
these edges meet at an angle $\pi-\mathcal O(h)$,
making the vertex nearly singular.

\begin{proposition}[Nearly singular boundary vertices]
\label{prop:sv-two-triangle}
Let $d=2$, $k\ge1$,
and let $\fla{\mathrm U}_h\times\fla{\mathrm P}_h$ be the Scott--Vogelius pair
$\mathcal P^k/\mathcal P^{k-1}_{\mathrm{disc}}$.
Suppose that a vertex $z\in\partial\fla\Omega_h$
belongs to exactly two triangles of $\fla{\mathcal T}_h$,
and that $z$ and its two neighbours on $\partial\fla\Omega_h$
lie on one $C^2$ arc of $\partial\Omega$.
Then $\fla\beta_h\le Ch_z$,
where $h_z$ is the larger diameter of the two triangles
and $C$ depends only on $k$, the shape regularity,
and the curvature of the arc.
Under \cref{ass:maps}(a), also $\beta_h\le Ch$.
\end{proposition}

\begin{proof}
Let $T_1,T_2$ be the triangles at $z$,
let $\mathbf t$ be the unit tangent of their common edge,
and let $\mathbf n_i$ be the outward unit normal
of the boundary edge of $T_i$.
For $\mathbf v_h\in\fla{\mathrm U}_h$,
set $\mathbf v_i:=\mathbf v_h|_{T_i}$.
Since $\mathbf v_i$ vanishes on the boundary edge of $T_i$,
$\nabla\mathbf v_i(z)=\mathbf a_i\mathbf n_i^T$
for some $\mathbf a_i\in\mathbb R^2$,
and continuity along the common edge gives
$(\mathbf n_1\cdot\mathbf t)\,\mathbf a_1
=(\mathbf n_2\cdot\mathbf t)\,\mathbf a_2$.
Hence
\[
\nabla\!\cdot\mathbf v_1(z)-\nabla\!\cdot\mathbf v_2(z)
=\mathbf a_1\cdot\Bigl(\mathbf n_1
-\frac{\mathbf n_1\cdot\mathbf t}{\mathbf n_2\cdot\mathbf t}\,
\mathbf n_2\Bigr),
\]
and, since $|\mathbf n_2\cdot\mathbf t|$ is bounded below
by shape regularity,
$|\nabla\!\cdot\mathbf v_1(z)-\nabla\!\cdot\mathbf v_2(z)|
\le C|\mathbf n_1-\mathbf n_2|\,|\nabla\mathbf v_1(z)|$.
Define $q_z$ to vanish outside $T_1\cup T_2$,
with $q_z|_{T_i}\in\mathcal P^{k-1}(T_i)$ determined by
\[
(q_z,r_1)_{T_1}+(q_z,r_2)_{T_2}=r_1(z)-r_2(z)
\qquad\forall r_i\in\mathcal P^{k-1}(T_i),\quad i=1,2.
\]
Taking $r_1=r_2=1$ shows that $q_z$ has zero mean,
hence $q_z\in\fla{\mathrm P}_h$.
Taking $r_i=\nabla\!\cdot\mathbf v_i$ gives
$b_{\fla\Omega_h}(\mathbf v_h,q_z)
=-\bigl(\nabla\!\cdot\mathbf v_1(z)-\nabla\!\cdot\mathbf v_2(z)\bigr)$.
The choice $r_1=1$, $r_2=0$ and the Cauchy--Schwarz inequality give
$\|q_z\|_{0,\fla\Omega_h}\ge|T_1|^{-1/2}\ge ch_z^{-1}$,
and an inverse estimate gives
$|\nabla\mathbf v_1(z)|\le Ch_z^{-1}|\mathbf v_h|_{1,T_1}$.
Therefore
\[
|b_{\fla\Omega_h}(\mathbf v_h,q_z)|
\le C|\mathbf n_1-\mathbf n_2|\,
\|\mathbf v_h\|_{1,\fla\Omega_h}\|q_z\|_{0,\fla\Omega_h}.
\]
The two boundary edges are chords of one $C^2$ arc,
so $|\mathbf n_1-\mathbf n_2|\le Ch_z$.
This proves $\fla\beta_h\le Ch_z$,
and \cref{thm:infsup-comparison} gives $\beta_h\le Ch$.
\end{proof}

Scott--Vogelius pairs with fully discontinuous pressures
are therefore not uniformly stable on mesh families containing such vertices,
on straight meshes or on meshes satisfying \cref{ass:maps}(a);
\cref{sec:numerics-sv} shows the effect on the convergence orders.
On Alfeld (barycentric) refinements of shape-regular meshes,
the pair with $k\ge d$ satisfies \cref{ass:stability}
\cite{guzman2018barycentric};
by \cref{thm:infsup-comparison},
the pair on the mesh obtained by curving the refined mesh
is then uniformly stable as well.

\subsection{Lenoir meshes}
\label{sec:lenoir}

Let $\hat K$ be the reference simplex.
For $K\in\mathcal T_h$, the maps
\begin{equation}\label{eq:element-maps}
F_{\fla K}\in[\mathcal P^1(\hat K)]^d,
\qquad
F_K\in[\mathcal P^k(\hat K)]^d,
\qquad
F_{\check K}:=\Phi_h|_K\circ F_K
\end{equation}
send $\hat K$ onto the straight element $\fla K$,
the computational element $K$,
and the exactly fitted element $\check K:=\Phi_h(K)\subset\Omega$,
and $\fla\Psi_h|_{\fla K}:=F_K\circ F_{\fla K}^{-1}$.
The local velocity and pressure functions of \eqref{eq:pushforward-spaces}
therefore pull back to
$[\mathcal P^k(\hat K)]^d$ and $\mathcal P^{k-1}(\hat K)$,
with the pressure mean subtracted globally.
We call this pair the isoparametric Hood--Taylor pair of degree $k$:
the element maps have the degree $k$ of the velocity,
and the pressure has degree $k-1$.

We consider the construction of Lenoir~\cite{lenoir1986optimal}
on domains with a piecewise sufficiently smooth boundary
whose corners and edges are matched by the mesh.
Elements having a boundary face or, in three dimensions, a boundary edge
are curved,
whereas the others remain affine with $F_{\check K}=F_K=F_{\fla K}$.
Although curving boundary faces in three dimensions
also bends interior faces of boundary
elements~\cite[Remark~1]{boffi2026piecewise},
the following standard geometric
estimates~\cite{ciarlet1972interpolation,lenoir1986optimal}
are elementwise and remain valid.

\begin{lemma}[Geometric regularity]
\label{lem:geometric-regularity}
There is a constant $C$,
independent of $h$ and of the element $K\in\mathcal T_h$,
such that, for every integer $0\le s\le k+1$,
\begin{align}
\|D^sF_K\|_{L^\infty(\hat K)}&\le C h_K^s,
&\|D^sF_K^{-1}\|_{L^\infty(K)}&\le C h_K^{-s},
\tag{a}\\
\|D^s(\Phi_h|_K-\mathrm{Id})\|_{L^\infty(K)}&\le C h_K^{k+1-s},
&\|D^s(\Phi_h^{-1}|_{\check K}-\mathrm{Id})\|_{L^\infty(\check K)}
&\le C h_K^{k+1-s},
\tag{b}\\
\|D(\fla\Psi_h|_{\fla K}-\mathrm{Id})\|_{L^\infty(\fla K)}&\le C h_K,
&\|D^s\fla\Psi_h|_{\fla K}\|_{L^\infty(\fla K)}&\le C.
\tag{c}
\end{align}
The bounds in part~(c) also hold for $\fla\Psi_h^{-1}$ on $K$.
For $0\le m\le k+1$,
composition with $\fla\Psi_h^{\pm1}$ and $\Phi_h^{\pm1}$
gives $H^m$-norm equivalences between $\fla K$ and $K$
and between $K$ and $\check K$
that are uniform in $h$ and $K$.
\end{lemma}

Since $h_K\le h$, part~(c) gives \cref{ass:maps}(a),
and part~(b) with $s=0,1$ gives \cref{ass:maps}(b) with $g=k$.
The element maps agree on shared faces,
and the elements $\fla K$, $K$, and $\check K$ partition
$\fla\Omega_h$, $\Omega_h$, and $\Omega$;
hence $\fla\Psi_h$ and $\Phi_h$ are homeomorphisms,
and they are bi-Lipschitz by parts~(b) and~(c),
since the domains are Lipschitz.
\Cref{ass:maps}(c) holds
because only elements that touch $\partial\Omega_h$ are curved.
Thus Lenoir meshes satisfy \cref{ass:maps} with $g=k$.
It remains to determine the approximation orders.

\begin{proposition}[Approximation by the isoparametric pair]
\label{prop:isoparametric-approximation}
Let $k\ge2$, $\mathbf u\in[H^{k+1}(\Omega)]^d\cap[H^1_0(\Omega)]^d$, and
$p\in H^k(\Omega)\cap L^2_0(\Omega)$.
Then
\begin{equation}\label{eq:concrete-approximation}
\mathcal A_h(\mathbf u,p)
\le C h^k\bigl(\|\mathbf u\|_{k+1,\Omega}+\|p\|_{k,\Omega}\bigr).
\end{equation}
Moreover, the first-order property \eqref{eq:first-order-approximation} holds
for all $\mathbf w\in[H^2(\Omega)\cap H^1_0(\Omega)]^d$ and
$r\in H^1(\Omega)\cap L^2_0(\Omega)$.
\end{proposition}

\begin{proof}
Set $\fla{\mathbf u}:=\mathbf u^\sharp\circ\fla\Psi_h$ and
$\fla p:=p^\sharp\circ\fla\Psi_h$.
On each element, Lagrange interpolation
and the norm equivalences of \cref{lem:geometric-regularity} give
\[
\|\fla{\mathbf u}-I_h^k\fla{\mathbf u}\|_{1,\fla K}
+\|\fla p-I_h^{k-1}\fla p\|_{0,\fla K}
\le Ch_K^k\bigl(\|\mathbf u\|_{k+1,\check K}+\|p\|_{k,\check K}\bigr),
\]
and summation over the elements, with $h_K\le h$,
bounds the interpolation errors on $\fla\Omega_h$
by the right-hand side of \eqref{eq:concrete-approximation}.
Because $\fla{\mathbf u}$ has zero trace,
$I_h^k\fla{\mathbf u}\in\fla{\mathrm U}_h$.
We map both interpolants to the curved mesh
and subtract the pressure mean over $\Omega_h$;
since $p^\sharp$ has zero mean,
this correction is bounded by the interpolation error.
The norm equivalences under $\fla\Psi_h$ then prove
\eqref{eq:concrete-approximation}.
For \eqref{eq:first-order-approximation},
the velocity $\mathbf w\in[H^2(\Omega)]^d$ is treated in the same way.
The pressure $r$ lies only in $H^1(\Omega)$,
so we replace Lagrange interpolation by the Scott--Zhang quasi-interpolant
onto continuous piecewise $\mathcal P^{k-1}$ functions on $\fla{\mathcal T}_h$,
which is first-order accurate in $L^2$ for $H^1$ functions,
with elementwise mesh sizes \cite{scott1990interpolation}.
\end{proof}

\begin{theorem}[Isoparametric Hood--Taylor elements]
\label{thm:concrete-order-k}
Let $k\ge2$,
let $\{\mathcal T_h\}$ be degree-$k$ Lenoir meshes
whose straight companions satisfy \eqref{eq:edge-condition},
and let $\mathrm U_h\times\mathrm P_h$ be
the isoparametric Hood--Taylor pair of degree $k$.
Then \cref{ass:maps} holds with $g=k$, \cref{ass:stability} holds,
and $\beta_h\ge\fla\beta/2$ for $h\le h_0$.
If $\mathbf u\in[H^{k+1}(\Omega)]^d$ and $p\in H^k(\Omega)$,
the error in \eqref{eq:parametric-error} is $\mathcal O(h^k)$,
and so is the error in \eqref{eq:computed-error}
for extensions in $[H^{k+1}(N)]^d\times H^k(N)$.
Under the dual regularity \eqref{eq:dual-regularity},
the velocity $L^2$ error in \eqref{eq:velocity-l2-remark}
is $\mathcal O(h^{k+1})$.
\end{theorem}

\begin{proof}
\Cref{ass:maps} holds with $g=k$ by \cref{lem:geometric-regularity},
and \cref{ass:stability} holds by \cref{prop:ht-stability},
so \cref{thm:infsup-comparison} gives the stability bound
with the threshold $h_0$ of \cref{rem:threshold-h0}.
\Cref{prop:isoparametric-approximation} gives
$\mathcal A_h(\mathbf u,p)\le Ch^k$ and,
together with \eqref{eq:dual-regularity},
property \eqref{eq:dual-approximation} with $s=1$
(\cref{rem:dual-approximation}).
The rates follow from \cref{thm:abstract-strang},
from \cref{cor:computed} with $V=N$,
and from \cref{thm:velocity-l2}.
\end{proof}

\subsection{Other geometry degrees}
\label{sec:regimes}

Now let the coordinate maps $F_K$ have degree $\ell$,
possibly distinct from $k$,
while keeping the mapped $\mathcal P^k/\mathcal P^{k-1}$ spaces.
Stability depends only on the companion pair and \cref{ass:maps}(a),
whereas approximation depends on the exact element maps $F_{\check K}$ through
\[
(\mathbf u^\sharp\circ\fla\Psi_h)\circ F_{\fla K}=\mathbf u\circ F_{\check K}
\qquad\text{on }\hat K .
\]
Whenever $\Phi_h$ is chosen so that
$\|D^sF_{\check K}\|_{L^\infty(\hat K)}\le Ch_K^s$ for $s\le k+1$,
smooth solutions yield $r_u=r_p=k$ regardless of $\ell$,
and \cref{cor:rates} gives the energy rate $\min\{k,g+\tfrac12\}$.
For example, the $\mathcal P^3/\mathcal P^2$ pair
on a straight-sided mesh ($\ell=1$, $F_K=F_{\fla K}$)
has $g=1$~\cite[Prop.~3.3]{boffi2026piecewise} and $r_u=r_p=3$,
yielding the guaranteed rate $h^{3/2}$.
For Lenoir-type maps of degree $\ell$,
\cref{ass:maps}(b) holds with $g=\ell$ or larger;
for a mesh generator's map, it must be checked,
since $\ell$ alone does not determine $g$.

\section{Numerical results}
\label{sec:numerics}

The experiments address two questions.
\Cref{sec:numerics-rates} tests the rates of \cref{cor:rates,thm:velocity-l2}
when convergence is limited either by the approximation orders
or by the geometry order.
\Cref{sec:numerics-sv} turns to Scott--Vogelius pairs
and shows what is lost without \cref{ass:stability}:
on meshes with a single nearly singular boundary vertex
(\cref{prop:sv-two-triangle}),
the pair loses convergence orders, on straight and on curved meshes.

\subsection{Setup}
\label{sec:numerics-setup}

On the unit disk $\Omega=\{x^2+y^2<1\}$, the stream function
$\psi=(1-r^2)^2\sin\!\big(\tfrac{\pi}{4}(x+y)\big)$ with $r^2=x^2+y^2$
defines $\mathbf u=(\partial_y\psi,-\partial_x\psi)$,
which is divergence-free and vanishes on the boundary,
and we set $p=\sin(2\pi x)\cos(2\pi y)$.
On the unit ball $\Omega=\{x^2+y^2+z^2<1\}$,
with $\rho=1-(x^2+y^2+z^2)$ and $\theta=\tfrac{\pi}{4}(x+y+z)$,
we choose
\[
\mathbf u=\nabla\times\bigl(\rho^2\sin\theta\,[1,2,3]^{\mathsf T}\bigr),
\qquad
p=\sin(2\pi x)\cos(2\pi y).
\]
In both cases, $\mathbf f=-\Delta\mathbf u+\nabla p$.
The load is assembled as $(\mathbf f,\mathbf v_h)_{\Omega_h}$,
as in \eqref{eq:discrete-problem},
and we measure the errors of the solution $(\mathbf u_h,p_h)$ by
\begin{align*}
\EuL&=\|\mathbf u-\mathbf u_h\|_{0,\Omega_h},
&\EuH&=\|\mathbf u-\mathbf u_h\|_{1,\Omega_h},\\
\EpL&=\|(p-p_h)-\overline{(p-p_h)}\|_{0,\Omega_h},
&\Div&=\|\nabla\!\cdot\mathbf u_h\|_{0,\Omega_h},
\end{align*}
where the overbar denotes the mean over $\Omega_h$.
The exact solutions are defined on $\mathbb R^d$,
so these are the quantities estimated
in \cref{cor:computed} with $V=N$ and in \cref{thm:velocity-l2}.

Hood--Taylor pairs $\mathcal P^k/\mathcal P^{k-1}$ have velocity degree $k$;
we also test the MINI pair $[\mathcal P^1+\mathrm{bubble}]^2/\mathcal P^1$
and the Scott--Vogelius pair $\mathcal P^4/\mathcal P^3_{\mathrm{disc}}$.
Let $\ell$ denote the degree of the coordinate map
($\ell=1$ corresponds to a straight-sided mesh).
Varying $\ell$ independently of $k$ separates geometric errors
from finite element approximation errors.
We use Gmsh maps for $\ell=1,2$ and Lenoir maps for $\ell=3,4$;
for these maps, \cref{ass:maps}(b) holds with $g=\ell$
(and possibly with a larger $g$; see \cref{sec:regimes}).
On the Gmsh meshes of \cref{sec:numerics-rates},
we halve $h$ from $0.4$ to $0.025$ in two dimensions
and from $0.4$ to $0.05$ in three dimensions.
All computations use degree-$20$ quadrature in FEniCSx/DOLFINx
(\texttt{dolfinx/dolfinx:v0.11.0}).

\subsection{Convergence rates}
\label{sec:numerics-rates}

For the combined velocity $H^1$ and pressure $L^2$ error,
\cref{cor:rates} gives the order $\min\{r_u,r_p,g+\tfrac12\}$.
\Cref{ass:maps}(b) alone would give $\min\{r_u,r_p,g\}$;
the two orders differ exactly when geometry limits convergence.
\Cref{tab:rate-summary} compares the predicted order
with the observed velocity $H^1$ rate for ten configurations,
and the two agree in all of them;
the Scott--Vogelius rows refer to the first mesh family of
\cref{sec:numerics-sv}.

\begin{table}[!htbp]
\centering
\small
\caption{Predicted and observed velocity $H^1$ rates.
Observed rates use the finest mesh levels.}
\label{tab:rate-summary}
\resizebox{0.8\textwidth}{!}{%
\begin{tabular}{@{}l c c c c c l@{}}
\toprule
Pair & $d$ & $\min\{r_u,r_p\}$ & $g$
 & $\min\{r_u,r_p,g+\tfrac12\}$
 & observed $\EuH$ & Table \\
\midrule
$\mathcal P^2/\mathcal P^1$ & 2 & 2 & 2 & 2   & 2.02 & \cref{tab:main-p2-gmsh2} \\
$\mathcal P^3/\mathcal P^2$ & 2 & 3 & 3 & 3   & 2.96 & \cref{tab:main-p3-lenoir3} \\
$\mathcal P^4/\mathcal P^3$ & 2 & 4 & 4 & 4   & 4.09 & \cref{tab:main-p4-lenoir4} \\
$\mathcal P^2/\mathcal P^1$ & 2 & 2 & 1 & 1.5 & 1.55 & \cref{tab:sub-p2-gmsh1} \\
$\mathcal P^3/\mathcal P^2$ & 3 & 3 & 3 & 3   & 2.98 & \cref{tab:3d-p3-lenoir3} \\
$\mathcal P^4/\mathcal P^3$ & 3 & 4 & 4 & 4   & 4.08 & \cref{tab:3d-p4-lenoir4} \\
MINI      & 2 & 1 & 1 & 1   & 1.01 & \cref{tab:mini-l1} \\
MINI      & 2 & 1 & 2 & 1   & 1.02 & \cref{tab:mini-l2} \\
$\mathcal P^4/\mathcal P^3_{\mathrm{disc}}$ & 2 & 4 & 1 & 1.5 & 1.50 & \cref{tab:sv-two-triangle} \\
$\mathcal P^4/\mathcal P^3_{\mathrm{disc}}$ & 2 & 4 & 4 & 4   & 4.05 & \cref{tab:sv-two-triangle} \\
\bottomrule
\end{tabular}%
}
\end{table}

\paragraph{Isoparametric Hood--Taylor elements, $g=k$}
In the matched tests, $r_u=r_p=g=k$,
and \cref{thm:concrete-order-k} predicts optimal convergence.
On the disk,
\cref{tab:main-p2-gmsh2,tab:main-p3-lenoir3,tab:main-p4-lenoir4} show that
the velocity $H^1$ and pressure $L^2$ rates approach $k$
and the velocity $L^2$ rate approaches $k+1$.
On the ball, we use Lenoir-curved tetrahedra with $\ell=k$;
every boundary tetrahedron has an interior vertex,
so condition \eqref{eq:edge-condition} holds.
In \cref{tab:3d-p3-lenoir3,tab:3d-p4-lenoir4},
the rates for $(\EuL,\EuH,\EpL)$ approach
$(4,3,3)$ for $\mathcal P^3/\mathcal P^2$ and
$(5,4,4)$ for $\mathcal P^4/\mathcal P^3$.

\paragraph{Straight-sided meshes, $g=1<k$}
With affine maps, boundary approximation limits convergence.
For the $\mathcal P^2/\mathcal P^1$ pair (\cref{tab:sub-p2-gmsh1}),
the velocity $H^1$ rate approaches the predicted order $g+\tfrac12=\tfrac32$,
exceeding the order $g=1$ obtained from \cref{ass:maps}(b) alone,
while the velocity $L^2$ rate approaches $g+1=2$
as predicted by \cref{thm:velocity-l2}.
The pressure converges near order $2$, consistent with \cref{cor:rates},
which bounds only the combined velocity-pressure error.

\begin{table}[!htbp]
\centering
\begin{minipage}[t]{0.49\textwidth}
\vspace{0pt}
\centering
\small
\caption{Hood--Taylor $\mathcal P^2/\mathcal P^1$, Gmsh map degree $\ell=2$.}
\label{tab:main-p2-gmsh2}
\resizebox{\linewidth}{!}{%
\begin{tabular}{@{}c cc cc cc@{}}
\toprule
$h$ & $\EuL$ & rate & $\EuH$ & rate & $\EpL$ & rate \\
\midrule
0.4    & 3.159e-02 & --   & 5.522e-01 & --   & 4.180e-01 & --   \\
0.2    & 3.476e-03 & 3.18 & 1.311e-01 & 2.07 & 8.977e-02 & 2.22 \\
0.1    & 4.175e-04 & 3.06 & 3.208e-02 & 2.03 & 2.068e-02 & 2.12 \\
0.05   & 5.078e-05 & 3.04 & 7.805e-03 & 2.04 & 4.983e-03 & 2.05 \\
0.025  & 6.270e-06 & 3.02 & 1.927e-03 & 2.02 & 1.234e-03 & 2.01 \\
\bottomrule
\end{tabular}%
}
\end{minipage}\hfill
\begin{minipage}[t]{0.49\textwidth}
\vspace{0pt}
\centering
\small
\caption{Hood--Taylor $\mathcal P^3/\mathcal P^2$, Lenoir map degree $\ell=3$.}
\label{tab:main-p3-lenoir3}
\resizebox{\linewidth}{!}{%
\begin{tabular}{@{}c cc cc cc@{}}
\toprule
$h$ & $\EuL$ & rate & $\EuH$ & rate & $\EpL$ & rate \\
\midrule
0.4    & 1.250e-03 & --   & 4.077e-02 & --   & 5.464e-02 & --   \\
0.2    & 1.517e-04 & 3.04 & 8.679e-03 & 2.23 & 1.107e-02 & 2.30 \\
0.1    & 1.666e-05 & 3.19 & 1.595e-03 & 2.44 & 1.886e-03 & 2.55 \\
0.05   & 1.228e-06 & 3.76 & 2.221e-04 & 2.84 & 2.558e-04 & 2.88 \\
0.025  & 8.054e-08 & 3.93 & 2.863e-05 & 2.96 & 3.272e-05 & 2.97 \\
\bottomrule
\end{tabular}%
}
\end{minipage}

\vspace{1em}

\begin{minipage}[t]{0.49\textwidth}
\vspace{0pt}
\centering
\small
\caption{Hood--Taylor $\mathcal P^4/\mathcal P^3$, Lenoir map degree $\ell=4$.}
\label{tab:main-p4-lenoir4}
\resizebox{\linewidth}{!}{%
\begin{tabular}{@{}c cc cc cc@{}}
\toprule
$h$ & $\EuL$ & rate & $\EuH$ & rate & $\EpL$ & rate \\
\midrule
0.4    & 2.242e-04 & --   & 9.025e-03 & --   & 1.369e-02 & --   \\
0.2    & 6.876e-06 & 5.03 & 5.616e-04 & 4.01 & 9.540e-04 & 3.84 \\
0.1    & 1.751e-07 & 5.30 & 2.908e-05 & 4.27 & 6.143e-05 & 3.96 \\
0.05   & 4.771e-09 & 5.20 & 1.572e-06 & 4.21 & 3.782e-06 & 4.02 \\
0.025  & 1.407e-10 & 5.08 & 9.246e-08 & 4.09 & 2.341e-07 & 4.01 \\
\bottomrule
\end{tabular}%
}
\end{minipage}\hfill
\begin{minipage}[t]{0.49\textwidth}
\vspace{0pt}
\centering
\small
\caption{Hood--Taylor $\mathcal P^2/\mathcal P^1$, Gmsh map degree $\ell=1$.}
\label{tab:sub-p2-gmsh1}
\resizebox{\linewidth}{!}{%
\begin{tabular}{@{}c cc cc cc@{}}
\toprule
$h$ & $\EuL$ & rate & $\EuH$ & rate & $\EpL$ & rate \\
\midrule
0.4    & 8.215e-02 & --   & 6.865e-01 & --   & 5.371e-01 & --   \\
0.2    & 1.907e-02 & 2.11 & 2.105e-01 & 1.71 & 1.267e-01 & 2.08 \\
0.1    & 4.738e-03 & 2.01 & 6.929e-02 & 1.60 & 3.094e-02 & 2.03 \\
0.05   & 1.162e-03 & 2.03 & 2.344e-02 & 1.56 & 7.607e-03 & 2.02 \\
0.025  & 2.875e-04 & 2.01 & 8.029e-03 & 1.55 & 1.917e-03 & 1.99 \\
\bottomrule
\end{tabular}%
}
\end{minipage}
\end{table}

\begin{table}[!htbp]
\centering
\begin{minipage}[t]{0.49\textwidth}
\vspace{0pt}
\centering
\small
\caption{Hood--Taylor $\mathcal P^3/\mathcal P^2$ on the ball,
Lenoir map degree $\ell=3$.}
\label{tab:3d-p3-lenoir3}
\resizebox{\linewidth}{!}{%
\begin{tabular}{@{}c cc cc cc@{}}
\toprule
$h$ & $\EuL$ & rate & $\EuH$ & rate & $\EpL$ & rate  \\
\midrule
0.4  & 1.685e-02 & --   & 3.933e-01 & --   & 2.612e-01 & --    \\
0.2  & 9.442e-04 & 4.16 & 4.580e-02 & 3.10 & 2.926e-02 & 3.16 \\
0.1  & 6.663e-05 & 3.82 & 5.993e-03 & 2.93 & 4.103e-03 & 2.83  \\
0.05 & 4.397e-06 & 3.92 & 7.619e-04 & 2.98 & 5.459e-04 & 2.91 \\
\bottomrule
\end{tabular}%
}
\end{minipage}\hfill
\begin{minipage}[t]{0.49\textwidth}
\vspace{0pt}
\centering
\small
\caption{Hood--Taylor $\mathcal P^4/\mathcal P^3$ on the ball,
Lenoir map degree $\ell=4$.}
\label{tab:3d-p4-lenoir4}
\resizebox{\linewidth}{!}{%
\begin{tabular}{@{}c cc cc cc@{}}
\toprule
$h$ & $\EuL$ & rate & $\EuH$ & rate & $\EpL$ & rate  \\
\midrule
0.4  & 3.122e-03 & --   & 8.247e-02 & --   & 9.070e-02 & --      \\
0.2  & 5.152e-05 & 5.92 & 3.018e-03 & 4.77 & 3.420e-03 & 4.73 \\
0.1  & 1.496e-06 & 5.11 & 1.770e-04 & 4.09 & 2.166e-04 & 3.98 \\
0.05 & 4.422e-08 & 5.08 & 1.049e-05 & 4.08 & 1.341e-05 & 4.01 \\
\bottomrule
\end{tabular}%
}
\end{minipage}
\end{table}

\paragraph{MINI pair}
The framework also covers other finite element pairs
that satisfy the stability condition.
For the MINI pair, \cref{tab:mini-l1,tab:mini-l2} show
first-order velocity $H^1$ convergence
with both linear and quadratic geometry:
$r_u=1<g+\tfrac12$, so velocity approximation limits convergence
and higher-order geometry does not change the rates.
The pressure converges at about order $3/2$,
consistent with the faster rate reported in \cite{cioncolini2019mini}.

\begin{table}[!htbp]
\centering
\begin{minipage}[t]{0.49\textwidth}
\vspace{0pt}
\centering
\small
\caption{MINI pair, Gmsh map degree $\ell=1$.}
\label{tab:mini-l1}
\resizebox{\linewidth}{!}{%
\begin{tabular}{@{}c cc cc cc@{}}
\toprule
$h$ & $\EuL$ & rate & $\EuH$ & rate & $\EpL$ & rate \\
\midrule
0.4    & 2.944e-01 & --   & 2.602e+00 & --   & 1.072e+00 & --   \\
0.2    & 7.652e-02 & 1.94 & 1.328e+00 & 0.97 & 4.017e-01 & 1.42 \\
0.1    & 2.039e-02 & 1.91 & 6.883e-01 & 0.95 & 1.292e-01 & 1.64 \\
0.05   & 5.224e-03 & 1.96 & 3.502e-01 & 0.98 & 4.985e-02 & 1.37 \\
0.025  & 1.296e-03 & 2.01 & 1.745e-01 & 1.01 & 1.807e-02 & 1.46 \\
\bottomrule
\end{tabular}%
}
\end{minipage}\hfill
\begin{minipage}[t]{0.49\textwidth}
\vspace{0pt}
\centering
\small
\caption{MINI pair, Gmsh map degree $\ell=2$.}
\label{tab:mini-l2}
\resizebox{\linewidth}{!}{%
\begin{tabular}{@{}c cc cc cc@{}}
\toprule
$h$ & $\EuL$ & rate & $\EuH$ & rate & $\EpL$ & rate \\
\midrule
0.4    & 2.672e-01 & --   & 2.782e+00 & --   & 1.008e+00 & --   \\
0.2    & 6.669e-02 & 2.00 & 1.394e+00 & 1.00 & 3.886e-01 & 1.38 \\
0.1    & 1.719e-02 & 1.96 & 7.078e-01 & 0.98 & 1.264e-01 & 1.62 \\
0.05   & 4.331e-03 & 1.99 & 3.558e-01 & 0.99 & 4.956e-02 & 1.35 \\
0.025  & 1.057e-03 & 2.04 & 1.759e-01 & 1.02 & 1.805e-02 & 1.46 \\
\bottomrule
\end{tabular}%
}
\end{minipage}
\end{table}

\subsection{Scott--Vogelius pairs and nearly singular boundary vertices}
\label{sec:numerics-sv}

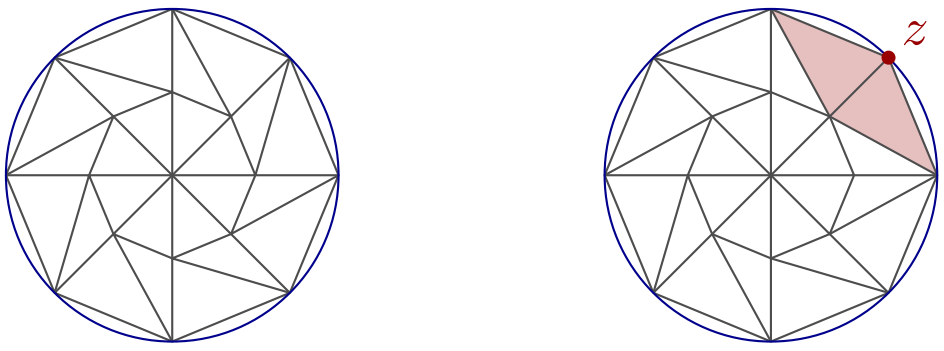
\begin{figure}[!htbp]
\centering
\begin{tikzpicture}[scale=1.1, line join=round,
  msh/.style={gray!60!black, line width=0.4pt},
  bdy/.style={blue!55!black, line width=0.4pt}]
  \foreach \a in {0,45,...,315}
    \draw[msh] (0,0) -- (\a:1) -- (\a+45:1) (\a:.5) -- (\a+45:.5)
      (\a:.5) -- (\a+45:1);
  \draw[bdy] (0,0) circle (1);
  \begin{scope}[xshift=3.6cm]
    \fill[red!60!black!25] (0:1) -- (45:1) -- (90:1) -- (45:.5) -- cycle;
    \foreach \a in {0,45,...,315}
      \draw[msh] (0,0) -- (\a:1) -- (\a+45:1) (\a:.5) -- (\a+45:.5);
    \foreach \a in {45,90,...,315} \draw[msh] (\a:.5) -- (\a+45:1);
    \draw[msh] (0:1) -- (45:.5);
    \draw[bdy] (0,0) circle (1);
    \fill[red!60!black] (45:1) circle (1.2pt) node[above right=-1.5pt] {$z$};
  \end{scope}
\end{tikzpicture}
\caption{The two meshes of $24$ triangles
whose uniform refinements form the mesh families of \cref{sec:numerics-sv};
the circle is $\partial\Omega$.
Left: every boundary vertex belongs to three triangles.
Right: one diagonal is flipped,
and the boundary vertex $z$ belongs to only two triangles (shaded);
it is nearly singular.}
\label{fig:sv-meshes}
\end{figure}

For the Scott--Vogelius pair $\mathcal P^4/\mathcal P^3_{\mathrm{disc}}$,
we test two mesh families on the disk obtained by uniform refinement
(placing new boundary vertices on the circle)
of the two $24$-triangle meshes in \cref{fig:sv-meshes},
which differ by a single boundary-adjacent diagonal.
Refinement preserves the number of triangles at the existing vertices:
on every level,
the first family has no boundary vertex belonging to only two triangles,
whereas the second family has exactly one, the nearly singular vertex $z$;
no interior vertex is singular or nearly singular.
By \cref{prop:sv-two-triangle},
the pair is not uniformly stable on the second family,
on straight or on curved meshes.
\Cref{tab:sv-two-triangle} reports the errors
for the disk test of \cref{sec:numerics-setup}
on straight meshes and their quartic Lenoir counterparts.

\begin{table}[!htbp]
\centering
\small
\caption{Scott--Vogelius $\mathcal P^4/\mathcal P^3_{\mathrm{disc}}$
on the two mesh families of \cref{fig:sv-meshes}:
errors on the straight meshes and on their quartic Lenoir versions.
On the straight meshes, $\Div$ is below $10^{-11}$.}
\label{tab:sv-two-triangle}
\resizebox{0.95\textwidth}{!}{%
\begin{tabular}{@{}c cc cc cc cc cc@{}}
\toprule
 & \multicolumn{4}{c}{straight meshes ($\ell=1$)}
 & \multicolumn{6}{c}{quartic Lenoir meshes ($\ell=4$)} \\
\cmidrule(lr){2-5}\cmidrule(l){6-11}
$h$ & $\EuH$ & rate & $\EpL$ & rate
 & $\EuH$ & rate & $\EpL$ & rate & $\Div$ & rate \\
\midrule
\multicolumn{11}{@{}l}{No nearly singular boundary vertex} \\
0.420 & 5.831e-01 & --   & 9.488e-01 & --      & 3.243e-03 & --   & 1.344e-02 & --   & 4.890e-04 & --   \\
0.222 & 2.093e-01 & 1.60 & 4.383e-01 & 1.21    & 2.123e-04 & 4.27 & 9.004e-04 & 4.23 & 2.606e-05 & 4.59 \\
0.114 & 7.508e-02 & 1.53 & 1.860e-01 & 1.28    & 1.312e-05 & 4.16 & 5.745e-05 & 4.12 & 1.283e-06 & 4.50 \\
0.058 & 2.681e-02 & 1.51 & 7.295e-02 & 1.37    & 8.044e-07 & 4.10 & 3.566e-06 & 4.08 & 6.001e-08 & 4.49 \\
0.029 & 9.537e-03 & 1.50 & 2.724e-02 & 1.43    & 4.956e-08 & 4.05 & 2.208e-07 & 4.05 & 2.730e-09 & 4.50 \\
\midrule
\multicolumn{11}{@{}l}{One nearly singular boundary vertex $z$} \\
0.420 & 6.620e-01 & --   & 3.860e+00 & --      & 5.291e-03 & --   & 2.435e-01 & --   & 4.870e-04 & --   \\
0.222 & 3.013e-01 & 1.23 & 5.307e+00 & $-0.50$ & 3.427e-04 & 4.29 & 3.927e-02 & 2.86 & 2.509e-05 & 4.64 \\
0.114 & 1.450e-01 & 1.09 & 6.167e+00 & $-0.22$ & 2.072e-05 & 4.20 & 5.321e-03 & 2.99 & 1.221e-06 & 4.52 \\
0.058 & 7.124e-02 & 1.04 & 6.624e+00 & $-0.10$ & 1.247e-06 & 4.12 & 6.777e-04 & 3.02 & 5.685e-08 & 4.50 \\
0.029 & 3.530e-02 & 1.02 & 6.859e+00 & $-0.05$ & 7.592e-08 & 4.07 & 8.482e-05 & 3.02 & 2.581e-09 & 4.50 \\
\bottomrule
\end{tabular}%
}
\end{table}

On the first family,
the velocity $H^1$ and pressure $L^2$ rates match \cref{cor:rates},
approaching $g+\tfrac12=\tfrac32$ on straight meshes
and $4$ on quartic meshes.

On the second family,
\cref{prop:sv-two-triangle} gives $\beta_h\le Ch$ for both geometries,
and convergence degrades.
On straight meshes,
the velocity $H^1$ rate drops to $1$ and the pressure fails to converge.
The vertex relations in the proof of \cref{prop:sv-two-triangle}
combined with pointwise zero divergence
force the discrete velocity gradient to vanish at $z$
on both adjacent triangles,
which for $\nabla\mathbf u(z)\ne0$ yields a local $H^1$ error
bounded below by $ch$,
consistent with the observed first-order rate.
On quartic meshes,
the velocity retains fourth-order convergence
while the pressure rate drops to $3$,
reflecting the factor $\beta_h^{-1}= O(h^{-1})$
in the pressure stability bound.
For both geometries,
the pressure error concentrates on the two triangles sharing $z$.

For both families,
the divergence error remains at solver tolerance on straight meshes:
the inclusion $\nabla\!\cdot\mathrm U_h\subset\mathrm P_h$
and the discrete constraint imply pointwise zero divergence.
Composition in \eqref{eq:pushforward-spaces} does not preserve this property
on curved elements.
On quartic meshes, the divergence vanishes on affine interior elements
and is confined to the boundary layer $\Layer$.
Its $L^2$ norm $\Div$ converges at the observed order $9/2$ on both families.

\section{Conclusions}
\label{sec:conclusion}

We analyzed parametric mixed finite element approximations
of the Stokes problem on curved domains,
with discrete spaces defined by composition with the geometric map,
decoupling stability and accuracy
via the two comparison maps of \cref{ass:maps}.

First, for any conforming pair,
the discrete inf-sup constants on a curved mesh
and on its straight-sided companion differ by $\mathcal O(h)$
(\cref{thm:infsup-comparison}),
reducing uniform stability on curved meshes
to that on their straight-sided companions.
This establishes uniform stability for isoparametric Hood--Taylor pairs
$\mathcal P^k/\mathcal P^{k-1}$ ($k\ge2$) in two and three dimensions
under the mesh condition \eqref{eq:edge-condition},
addressing the gap noted in~\cite{vonWahl2026benchmark}.
By contrast, for Scott--Vogelius pairs
$\mathcal P^k/\mathcal P^{k-1}_{\mathrm{disc}}$,
nearly singular boundary vertices preclude uniform stability
on both straight and curved meshes,
leading to a one-order pressure rate loss on quartic meshes
and pressure nonconvergence on straight meshes in our experiments.

Second, for a geometry order $g$ independent of the finite element degrees,
the energy error against the lifted solution is bounded
by the best-approximation error
plus an $\mathcal O(h^{g+1/2})$ geometric error (\cref{thm:abstract-strang}),
which requires only $L^2$ data on Lipschitz domains and shape-regular meshes
thanks to a boundary strip estimate for weak Stokes solutions.
Under a dual approximation property,
the geometric error in the velocity $L^2$ norm improves
to $\mathcal O(h^{g+1})$ (\cref{thm:velocity-l2}),
while energy errors against extensions of the solution to $\Omega_h$
require $H^2\times H^1$ regularity
only near the approximated part of $\partial\Omega$
(\cref{cor:computed}).
These estimates recover the rates $h^{3/2}$ and $h^2$ of the scalar case
on straight-sided meshes~\cite{boffi2026piecewise}
and yield optimal convergence for isoparametric Hood--Taylor elements
in two and three dimensions.


\section*{AI disclosure}
The authors used GPT 5.6 Sol and Astra 6.0
to assist with the development of the computational codes.
Various Claude models, ranging from Opus 5.0 to Fable 5.2,
were used to help organize and polish the manuscript and check the proofs.
The authors remain fully responsible for the content of this manuscript.

\section*{Acknowledgments}
This research started when Ridgway Scott visited KAUST during October 2025. 
He mentioned this open problem to us and we are grateful for our 
fruitful discussions.
DB is a member of the INdAM research group GNCS.
The work of DB and HL was partially supported
by KAUST -- CRG13-2025 grant (6911).

\bibliographystyle{siamplain}
\bibliography{references}
\end{document}